\documentclass[reqno,a4paper,11pt]{amsart}
\usepackage{amsmath,amssymb,mathrsfs}
\usepackage{amsthm}
\usepackage{varwidth}
\usepackage[
centering,
left = 2.4cm,
right = 2.4cm,
top = 2.6 cm,
bottom = 2.2 cm
]{geometry}
\usepackage{graphicx,mathtools}
\usepackage[square, comma, sort&compress, numbers]{natbib}

\usepackage[svgnames]{xcolor}

\usepackage{todonotes}
\makeatletter
\define@key{todonotes}{Yichen}[]{%
	\setkeys{todonotes}{author=\textbf{Yichen},inline,color=red!20}}%
\makeatother

\usepackage{tikz}
\usepackage{bm,stmaryrd}
\usepackage{enumitem}
\usepackage[toc,page]{appendix}
\usepackage[pdfencoding=auto,colorlinks = true,citecolor = red,linkcolor = blue,anchorcolor = blue,urlcolor = blue]{hyperref}
\theoremstyle{plain}
\newtheorem{theorem}{Theorem}[section]
\newtheorem{corollary}{Corollary}[section]

\newtheorem{lemma}[theorem]{Lemma}
\newtheorem{proposition}{Proposition}[section]

\newtheorem{remark}{Remark}[section]

\numberwithin{equation}{section}

\newcommand{\dt}{\,\textup{d}t}
\newcommand{\dd}{\mathrm{d}}
\newcommand{\ddt}{\frac{\dd}{\dd t}}
\newcommand{\RR}{\mathbb{R}^2}
\newcommand{\intr}{\int_{\RR}}
\newcommand{\dx}{\,\textup{d}x}

\newcommand{\LL}{L^2(\RR)}

\allowdisplaybreaks[4]

\title[Global classical solutions for the planar KSNS system]{Global classical solution to the Cauchy problem of the two-dimensional Keller-Segel-Navier-Stokes system}

\author{Yichen Zhang}
\address{Department of Mathematics, Sichuan University, Chengdu 610065, People's Republic of China}
\email{yczhang@stu.scu.edu.cn}


\begin{document}

	\begin{abstract}
        The Keller-Segel-Navier-Stokes system
        \begin{align}\label{abs-ksns}
        	\begin{cases}
        		\partial_t n+u\cdot\nabla n=\Delta n-\nabla\cdot(n\nabla c),\\
        		\partial_t c+u\cdot\nabla c=\Delta c-c+n,\\
        		\partial_t u+(u\cdot\nabla)u=\Delta u-\nabla p+n\nabla\phi,\\
        		\nabla\cdot u=0,
        	\end{cases}
        	\tag{$\star$}
        \end{align}
        is considered in $\RR$ with $\phi\in W^{2,\infty}(\RR)$. When the second equation in \eqref{abs-ksns} is replaced by the Poisson equation $-\Delta c=n$, Wang, Wei, and Zhang \cite{WWZ26} proved the global existence of strong solutions to the Cauchy problem for \eqref{abs-ksns}, provided $m:=\intr n_0\dx\le 8\pi$. Their argument rests on a differential inequality for the cumulative mass of the rearranged density; however, the fact that the signal satisfies a parabolic equation prevents us from obtaining an analogous inequality. Motivated by \cite{Wink20,DWZ26} and given suitable regularity of the initial data, we prove that the Cauchy problem associated with \eqref{abs-ksns} admits a unique global classical solution whenever the total mass satisfies $m<8\pi$.
	\end{abstract}

	\maketitle
    %\tableofcontents

    \section{Introduction}

    We study the critical mass in the Cauchy problem for the two-dimensional Keller-Segel-Navier-Stokes system
    \begin{align}\label{ksnssystem}
        \begin{cases}
            \partial_t n+u\cdot\nabla n=\Delta n-\nabla\cdot(n\nabla c),\\
            \partial_t c+u\cdot\nabla c=\Delta c-c+n,\\
            \partial_t u+(u\cdot\nabla)u=\Delta u-\nabla p+n\nabla\phi,\\
            \nabla\cdot u=0
        \end{cases}
        \quad\text{in }\RR\times(0,\infty).
    \end{align}
    Here $n$ is the cell density, $c$ the signal concentration, $u$ the fluid velocity, $p$ the pressure and $\phi$ a prescribed potential.

    Without the fluid coupling, \eqref{ksnssystem} reduces to the classical Keller-Segel system \cite{KS70,KS71}
    \begin{align}\label{kssystem}
        \begin{cases}
            \partial_t n=\Delta n-\nabla\cdot(n\nabla c),\\
            \partial_t c=\Delta c-c+n
        \end{cases}
        \quad\text{in }\RR\times(0,\infty).
    \end{align}
    For this system, the total mass \(m:=\intr n_0\dx\) plays an important role in the well-posedness of the associated Cauchy problem (\cite{CP81,BB01}). Indeed, shortly after the system \eqref{kssystem} was proposed in the 1970s, it was conjectured that there exists a critical cell-density threshold distinguishing between global existence and finite-time blow-up (\cite{Nanjundiah1973,Childress1984,CP81,BB01}). More precisely, the value \(8\pi\) is critical in the following sense: if \(m\le 8\pi\), then the solution exists globally in time (\cite{CC08,Miz13,Hos26,NagOga11}); whereas if \(m>8\pi\), one can find initial data such that the corresponding solution blows up in finite time (\cite{Miz20JMPA,Miz20SIAM,Schweyer2014}). If the second equation in \eqref{kssystem} is replaced by the Poisson equation \(-\Delta c=n\), the critical mass remains \(8\pi\) (see, for instance, \cite{Nag11,NagOga16,DP04,BDP06,BCM08,Wei18}).
    
    In the study of the critical mass threshold of system \eqref{kssystem}, the key ingredient is the energy functional $E(t)$,
    \begin{align*}
    	E(t):=\intr (1+n)\log(1+n)\dx-\intr nc\dx+\frac{1}{2}\left(\intr c^2\dx+\intr|\nabla c|^2\dx\right).
    \end{align*}
    which enjoys the following property:
    \begin{align*}
    	&\ddt E(t)+\intr|\partial_t c|^2\dx+\intr n|\nabla(\log(1+n)-c)|^2\dx+\intr|\nabla(\log(1+n)-\tfrac{1}{2}c)|^2\dx\nonumber\\
    	&\quad=\frac{1}{4}\intr|\nabla c|^2\dx\quad\text{for all }t>0.
    \end{align*}
    Together with the Trudinger-Moser type inequality and its optimal constant, for any $s>0$, one can find $K>0$ such that
    \begin{align*}
    	\intr nc\dx\le\intr(1+n)\log(1+n)\dx+\frac{1}{16\pi}\left[m+\frac{1}{s}\left(m+\|c_0\|_{L^1(\RR)}\right)\right]\intr|\nabla c|^2\dx+K
    \end{align*}
    for all $t\in(0,T_{\max})$ with $T_{\max}$ denoting the maximum existence time (see \cite[Lemmas 2.1, 2.2]{Miz13} for details). Hence, the assumption $m<8\pi$ allows us to deduce some basic bounds, which can be regarded as the starting point of the bootstrap argument that leads to the global extension of the local solution.
    
    The possible effects arising from the interplay between chemotaxis systems and liquid environments have become an important line of research in the recent literature on cross-diffusion models. Findings from the analytical literature over the past few years indicate that various forms of such interaction—which are clearly relevant in several application contexts \cite{Tuval05,Triebel17,Suzuki18,DeutschDormann17}—may indeed have a nontrivial impact on chemotaxis systems, at least in certain cases where the fluid flow can be regarded as externally prescribed \cite{HuKiselevYao25,KiselevXu16,IyerXuZlatovs21,LiXiangXu25,ZengZhangZi21,BedrossianHe17,CuiWangWang26,CCWZ26,Wink20aam}.
    
    However, the extent to which such couplings to fluid flows affect the solution behavior of Keller-Segel-type chemotaxis systems appears to have been insufficiently studied so far; in particular, when coupling to the Navier-Stokes equations is introduced, it remains unclear to what extent spatially planar versions of such systems retain their explosion-free and essentially diffusion-dominated character.

    In this direction, Wang, Wei, and Zhang \cite{WWZ26} made a decisive advance in which they studied the following parabolic-elliptic Keller-Segel system coupled to the Navier-Stokes equations
    \begin{align}\label{pe-ksnssystem}
    	\begin{cases}
    		\partial_t n+u\cdot\nabla n=\Delta n-\nabla\cdot(n\nabla c),\\
    		-\Delta c=n,\\
    		\partial_t u+(u\cdot\nabla)u=\Delta u-\nabla p+n\nabla\phi,\\
    		\nabla\cdot u=0
    	\end{cases}
    	\quad\text{in }\RR\times(0,\infty).
    \end{align}
    Under the basic regularity assumption for the initial data $0\le n_0\in L^1(\RR)\cap L^\infty(\RR)$, $u_0\in W^{1,2}_\sigma(\RR)$, and $\nabla\phi\in L^\infty((0,\infty);L^\infty(\RR))$, they proved global existence of strong solutions whenever $m\le8\pi$. In particular, the striking point is that they eliminate the velocity before estimating the density. Letting $n^*(\cdot,t)$ denote the decreasing rearrangement of $n(\cdot,t)$, Wang, Wei, and Zhang \cite[Propositions~3.1 and 3.2]{WWZ26} proved that the cumulative mass satisfies the scalar differential inequality
    \[
        k(s,t)=\int_0^s n^*(\sigma,t)\,\dd\sigma,\quad
        \partial_t k\le4\pi s\,\partial_{ss}k+k\,\partial_s k.
    \]
    Using their comparison principle, they showed the global existence of solutions provided $m\le8\pi$.
    
    Unfortunately, the rearrangement and comparison argument developed in \cite{WWZ26} cannot be applied directly to the case where the signal satisfies the parabolic equation appearing in system \eqref{ksnssystem}, even for \eqref{kssystem}. Indeed, following the idea in \cite{WWZ26}, for a fixed positive value \(\rho\), one may infer from the second equation in \eqref{kssystem} that
    \begin{align*}
    	-\int_{\{n>\rho\}}\nabla\cdot(n\nabla c)\dx
    	&=-\rho\int_{\{n>\rho\}}\Delta c\dx\\
    	&=k\partial_s k-\rho\int_{\{n>\rho\}}c\dx
    	-\rho\int_{\{n>\rho\}}(\partial_t c+u\cdot\nabla c)\dx.
    \end{align*}
    If the signal satisfies the Poisson equation in \eqref{pe-ksnssystem}, the right-hand side reduces to \(k\,\partial_s k\). However, the last two integrals on the right-hand side have no definite sign and cannot be expressed in terms of \(k\) alone.
    
    The present work aims to address the critical mass problem for the fully parabolic Keller-Segel system coupled to the Navier-Stokes equations: as in the classical Keller-Segel system, under the condition that the initial mass is less than \(8\pi\), we establish global classical solvability for the corresponding two-dimensional Keller-Segel-Navier-Stokes system. More precisely, we shall study the following Cauchy problem:
    \begin{align}\label{problem}
        \begin{cases}
            \partial_t n+u\cdot\nabla n=\Delta n-\nabla\cdot(n\nabla c)&\text{in }\RR\times(0,\infty),\\
            \partial_t c+u\cdot\nabla c=\Delta c-c+n &\text{in }\RR\times(0,\infty),\\
            \partial_t u+(u\cdot\nabla)u=\Delta u-\nabla p+n\nabla\phi &\text{in }\RR\times(0,\infty),\\
            \nabla\cdot u=0 &\text{in }\RR\times(0,\infty),\\
            (n,c,u)(\cdot,0)=(n_0,c_0,u_0) &\text{in }\RR.
        \end{cases}
    \end{align}
    We assume that the potential is independent of time and satisfies
    \begin{align}\label{eqn-phi condition}
        \phi\in W^{2,\infty}(\RR),
    \end{align}
    and we prescribe initial data satisfying
    \begin{align}\label{eqn-initial condition}
        \begin{cases}
            n_0\in BUC(\RR)\cap L^1(\RR),\quad n_0\ge0,\quad n_0\not\equiv0,\\
            c_0\in W^{1,1}(\RR)\cap W^{1,4}(\RR),\quad c_0\ge0,\\
            u_0\in W^{1,2}_\sigma(\RR).
        \end{cases}
    \end{align}
    Here $BUC(\RR)$ denotes the space of bounded uniformly continuous functions, and $W^{1,2}_\sigma(\RR):=\{v\in W^{1,2}(\RR;\RR):\nabla\cdot v=0\}$.
    
    It is worth noting that, for the Neumann-Neumann-Dirichlet initial-boundary value problem associated with \eqref{problem}, Winkler first showed that if \(m<2\pi\), then the corresponding problem admits a global generalized solution that is eventually smooth (\cite{Wink20SIMA}). Subsequently, this result was extended to the range \(m<4\pi\) in \cite{DWZ26}. Since, in the bounded-domain setting, the subtle structural information encoded in \eqref{problem} provided the basis for establishing global existence in the subcritical case in \cite{DWZ26}, a central challenge in our analysis is to examine how far an analogous property can persist when the spatial domain becomes unbounded. A key step in this direction is to use the whole-space version of the two-dimensional Moser-Trudinger type inequality (\cite{Ruf05}) to establish the coercivity of an energy functional of the following form:
    \begin{align*}%\label{eqn-def of E-intro}
    	\mathscr{E}(t)&:=\intr[(1+n(x,t))\log(1+n(x,t))-n(x,t)]\dx-\intr n(x,t)c(x,t)\dx\nonumber\\
    	&\quad+\frac{1}{2}\intr c^2(x,t)\dx+\frac{1}{2}\intr|\nabla c(x,t)|^2\dx.
    \end{align*}
    With this in hand, we follow the approach developed in \cite{DWZ26} to handle the strong coupling term on the right-hand side of \eqref{eqn-evolution of chemotactic free energy}. Therefore, as seen in Proposition \ref{prop-evolution of coupled energy}, this information will enable us to find $M,\ell,K>0$ such that
    \begin{align*}
    	\ddt\mathscr L(t)+\|\nabla u\|_{L^2(\RR)}^2+\frac{\mathscr D(t)}{8(M+\mathscr E(t))}\le K(1+\mathscr L(t)),
    \end{align*}
    where
    \[
    	\mathscr D(t):=\intr\left[\frac{|\nabla n-n\nabla c|^2}{1+n}+|\Delta c-c+n|^2\right]\dx,\quad\mathscr L(t):=\log(M+\mathscr E(t))+\ell\|u(t)\|_{L^2(\RR)}^2.
    \]
    As a consequence, we will obtain our main result on global classical solvability.
    \begin{theorem}\label{th-1}
		Assume \eqref{eqn-phi condition} and \eqref{eqn-initial condition}. If the initial mass satisfies
		\begin{align}\label{eqn-initial mass condition-subcritical}
			m:=\intr n_0\dx<8\pi,
		\end{align}
        then the Cauchy problem \eqref{problem} admits a unique global classical solution in the class
        \begin{align*}
        	\begin{cases}
        		n\in C([0,\infty);BUC(\RR)\cap L^1(\RR))\cap C^{2,1}(\RR\times(0,\infty)),\\
        		c\in C([0,\infty);W^{1,1}(\RR)\cap W^{1,4}(\RR))\cap C^{2,1}(\RR\times(0,\infty)),\\
        		u\in C([0,\infty);W^{1,2}_\sigma(\RR))\cap C^{2,1}(\RR\times(0,\infty);\RR),\\
        		p\in C^{1,0}(\RR\times(0,\infty)).
        	\end{cases}
        \end{align*}
        We identify pressures differing by a continuous function of time.
	\end{theorem}

    \begin{remark}\label{rem-critical-mass}
    	\rm
        At \(m=8\pi\), the factor \(1-\sqrt{\frac{m}{8\pi}}\) vanishes in both the free energy estimate \eqref{eqn-1351-3} and the interpolation argument \eqref{eqn-1520-1}. Hence, the critical-mass case calls for a new method. In a forthcoming paper, we will develop such a method and establish global existence of classical solutions to \eqref{problem} at the critical mass.
    \end{remark}
    
    %\begin{remark}
    %	\rm
    %	In $\mathbb T\times\mathbb R$, Chen, Cui, Wang, and Zhang \cite{CCWZ26} proved global existence for arbitrary mass provided the background Couette flow is sufficiently strong relative to the data. In Theorem~\ref{th-1} the mass restriction is independent of both the size and the structure of the initial velocity.
    %\end{remark}

    \section{Global existence for subcritical mass}
    We first make sure that the Cauchy problem \eqref{problem} admits a unique global classical solution locally in time. The proof of this part will be proposed in Appendix \ref{app-local existence}.
    \begin{proposition}\label{prop-local existence}
    	Let \eqref{eqn-phi condition} and \eqref{eqn-initial condition} hold. There exist $T_{\max}\in(0,\infty]$ and a unique classical solution $(n,c,u,p)$ of problem \eqref{problem} such that
    	\begin{align}\label{eqn-regularity of local classical solutions}
    		\begin{cases}
    			n\in C([0,T_{\max});BUC(\RR)\cap L^1(\RR))\cap C^{2,1}(\RR\times(0,T_{\max})),\\
    			c\in C([0,T_{\max});W^{1,1}(\RR)\cap W^{1,4}(\RR))\cap C^{2,1}(\RR\times(0,T_{\max})),\\
    			u\in C([0,T_{\max});W^{1,2}_\sigma(\RR))\cap C^{2,1}(\RR\times(0,T_{\max});\RR),\\
    			p\in C^{1,0}(\RR\times(0,T_{\max})).
    		\end{cases}
    	\end{align}
    	Here $p$ is unique up to the addition of a continuous function of time. Moreover, $n,c>0$ in $\RR\times(0,T_{\max})$, and
    	\begin{align}\label{eqn-mass conservation}
    		\intr n(x,t)\dx=\intr n_0(x)\dx\quad\text{for all }t\in(0,T_{\max}),
    	\end{align}
    	as well as
    	\begin{align}\label{eqn-extensibility}
    		\text{if }T_{\max}<\infty,\text{ then }\limsup_{t\nearrow T_{\max}}\|n(\cdot,t)\|_{L^\infty(\RR)}=\infty.
    	\end{align}
    \end{proposition}

    Throughout this section we consider the local classical solution of Proposition \ref{prop-local existence} and assume \eqref{eqn-initial mass condition-subcritical}. In view of \eqref{eqn-mass conservation}, we know that $\|n(\cdot,t)\|_{L^1(\RR)}=m$ for all $0\le t<T_{\max}$.
    
    Following Winkler \cite[(2.12)]{Wink20}, we choose a nonincreasing cut-off function $\xi\in C^\infty(\mathbb R)$ with $\xi\equiv1$ on $(-\infty,0]$ and $\xi\equiv0$ on $[1,\infty)$. For $R>0$ we set
    \begin{align}\label{eqn-def of cutoff xiR}
    	\zeta_R(x):=\xi(|x|-R),\quad x\in\RR.
    \end{align}
    The function $\zeta_R$ is radial about the origin and satisfies
    \[
    0\le\zeta_R\le1,\quad \zeta_R\equiv1\ \text{in } B_R,\quad
    \operatorname{supp}\zeta_R\subset\overline B_{R+1},\quad
    \operatorname{supp}\nabla\zeta_R\subset\overline B_{R+1}\setminus B_R.
    \]
    Let $A_R=B_{R+1}\setminus B_R$. For $R\ge1$ we have
    \begin{align}\label{eqn-cutoff bounds}
    	|\nabla\zeta_R|+|\Delta\zeta_R|
    	\le\big(2\|\xi'\|_{L^\infty(\mathbb R)}+\|\xi''\|_{L^\infty(\mathbb R)}\big)\mathbf 1_{A_R}.
    \end{align}
    
    Moreover, for $1\le q<\infty$ and $f\in C([0,T];L^q(\RR))$ we have
    \begin{align}\label{eqn-uniform tails}
    	\lim_{R\to\infty}\sup_{0\le t\le T}\|f(\cdot,t)\|_{L^q(\RR\setminus B_R)}=0.
    \end{align}

    \subsection{The modified free energy and its evolution}
    For $0\le t<T_{\max}$ we define
	\begin{align}\label{eqn-def of E}
		\mathscr{E}(t)&:=\intr[(1+n(x,t))\log(1+n(x,t))-n(x,t)]\dx-\intr n(x,t)c(x,t)\dx\nonumber\\
		&\quad+\frac{1}{2}\intr c^2(x,t)\dx+\frac{1}{2}\intr|\nabla c(x,t)|^2\dx.
	\end{align}

	\begin{lemma}\label{lem:evolution of chemotactic free energy}
		The functional $\mathscr{E}$ defined in \eqref{eqn-def of E} extends continuously to $t=0$ and belongs to $C^1((0,T_{\max}))$. Moreover, for all $t\in(0,T_{\max})$ we have
		\begin{align}\label{eqn-evolution of chemotactic free energy}
			&\ddt\mathscr{E}(t)+\intr\left[\frac{|\nabla n-n\nabla c|^2}{1+n}+|\Delta c-c+n|^2\right]\dx\nonumber\\
			&\quad=\intr\frac{(\nabla n-n\nabla c)\cdot\nabla c}{1+n}\dx
			-\intr\nabla c\cdot(\nabla u\cdot\nabla c)\dx.
		\end{align}
	\end{lemma}

	\begin{proof}
		Fix $T\in(0,T_{\max})$. From \eqref{eqn-regularity of local classical solutions}, interpolation and the embedding $W^{1,2}(\RR)\hookrightarrow L^4(\RR)$ we infer that
		\begin{align*}
			n,c,\nabla c,u\in C([0,T];L^2(\RR)\cap L^4(\RR)),\quad
			n\in C([0,T];L^\infty(\RR)),\quad
			\nabla u\in C([0,T];L^2(\RR)).
		\end{align*}
		For $r,s\ge0$ we have
		\begin{align*}
			0\le(1+s)\log(1+s)-s
			=\int_0^s\log(1+\sigma)\,\mathrm d\sigma\le\frac{s^2}{2},\quad
			\left|\int_r^s\log(1+\sigma)\,\mathrm d\sigma\right|\le(r+s)|r-s|.
		\end{align*}
		Hence, using the positivity of solution guaranteed by Proposition \ref{prop-local existence} and H\"older's inequality, we obtain that $\mathscr{E}\in C([0,T])$, and
		\begin{align*}
			\mathscr{E}(0)=\intr\left[(1+n_0)\log(1+n_0)-n_0-n_0c_0
			+\frac{c_0^2}{2}+\frac{|\nabla c_0|^2}{2}\right]\dx.
		\end{align*}

		Following \cite[Lemma~3.1, pp.~5023-5027]{Wink20}, for $R\ge1$ we use the cut-off function $\zeta_R$ from \eqref{eqn-def of cutoff xiR} to define
		\begin{align*}
			\mathscr{E}_R(t):=\intr\zeta_R^2
			\left[(1+n)\log(1+n)-n-nc+\frac{c^2}{2}+\frac{|\nabla c|^2}{2}\right]\dx,
		\end{align*}
		which fulfills $\mathscr{E}_R\in C([0,T])$. Note that integrating by parts, we obtain
		\begin{align*}
			\frac{1}{2}\ddt\intr\zeta_R^2|\nabla c|^2\dx
			&=\sum_{i=1}^2\langle\partial_i c_t,\zeta_R^2\partial_i c\rangle
			=-\intr c_t\nabla\cdot(\zeta_R^2\nabla c)\dx\\
			&=-\intr\zeta_R^2\Delta c\,c_t\dx
			-2\intr\zeta_R c_t\nabla\zeta_R\cdot\nabla c\dx.
		\end{align*}
		We therefore arrive at that, for all $t\in(0,T)$,
		\begin{align}\label{eqn-1423-1}
			\ddt\mathscr{E}_R(t)
			&=\intr\zeta_R^2\big(\log(1+n)-c\big)n_t\dx
			-\intr\zeta_R^2(\Delta c-c+n)c_t\dx\nonumber\\
			&\quad-2\intr\zeta_R c_t\nabla\zeta_R\cdot\nabla c\dx\nonumber\\
			&=\intr\zeta_R^2\big(\log(1+n)-c\big)\nabla\cdot(\nabla n-n\nabla c)\dx\nonumber\\
			&\quad-\intr\zeta_R^2|\Delta c-c+n|^2\dx
			-2\intr\zeta_R c_t\nabla\zeta_R\cdot\nabla c\dx\nonumber\\
			&\quad-\intr\zeta_R^2\big(\log(1+n)-c\big)u\cdot\nabla n\dx\nonumber\\
			&\quad+\intr\zeta_R^2(\Delta c-c+n)u\cdot\nabla c\dx.
		\end{align}
		Since
		\begin{align*}
			\nabla\big(\log(1+n)-c\big)
			=\frac{\nabla n}{1+n}-\nabla c
			=\frac{\nabla n-n\nabla c}{1+n}-\frac{\nabla c}{1+n},
		\end{align*}
		we see that
		\begin{align}\label{eqn-1423-2}
			&\intr\zeta_R^2\big(\log(1+n)-c\big)\nabla\cdot(\nabla n-n\nabla c)\dx\nonumber\\
			&=-\intr\zeta_R^2\nabla\big(\log(1+n)-c\big)\cdot(\nabla n-n\nabla c)\dx\nonumber\\
			&\quad-2\intr\zeta_R\big(\log(1+n)-c\big)\nabla\zeta_R\cdot(\nabla n-n\nabla c)\dx\nonumber\\
			&=-\intr\zeta_R^2\frac{|\nabla n-n\nabla c|^2}{1+n}\dx
			+\intr\zeta_R^2\frac{(\nabla n-n\nabla c)\cdot\nabla c}{1+n}\dx\nonumber\\
			&\quad-2\intr\zeta_R\big(\log(1+n)-c\big)\nabla\zeta_R\cdot(\nabla n-n\nabla c)\dx.
		\end{align}
		Moreover, we know that
		\begin{align*}
			&\intr\zeta_R^2\Delta c\,(u\cdot\nabla c)\dx\\
			&=-\sum_{i,j=1}^2\intr\zeta_R^2\partial_i c\,\partial_i u_j\,\partial_j c\dx
			-\sum_{i,j=1}^2\intr\zeta_R^2u_j\partial_i c\,\partial_{ij}c\dx-2\intr\zeta_R(u\cdot\nabla c)\nabla\zeta_R\cdot\nabla c\dx\\
			&=-\intr\zeta_R^2\nabla c\cdot(\nabla u\cdot\nabla c)\dx
			-\intr\zeta_R^2u\cdot\nabla\left(\frac{|\nabla c|^2}{2}\right)\dx-2\intr\zeta_R(u\cdot\nabla c)\nabla\zeta_R\cdot\nabla c\dx,
		\end{align*}
		which yields that
		\begin{align}\label{eqn-1423-3}
			&-\intr\zeta_R^2\big(\log(1+n)-c\big)u\cdot\nabla n\dx
			+\intr\zeta_R^2(\Delta c-c+n)u\cdot\nabla c\dx\nonumber\\
			&=-\intr\zeta_R^2u\cdot\nabla
			\left[(1+n)\log(1+n)-n-nc+\frac{c^2}{2}\right]\dx
			+\intr\zeta_R^2\Delta c\,(u\cdot\nabla c)\dx\nonumber\\
			&=-\intr\zeta_R^2\nabla c\cdot(\nabla u\cdot\nabla c)\dx
			-2\intr\zeta_R(u\cdot\nabla c)\nabla\zeta_R\cdot\nabla c\dx\nonumber\\
			&\quad+2\intr\zeta_R(u\cdot\nabla\zeta_R)
			\left[(1+n)\log(1+n)-n-nc+\frac{c^2}{2}+\frac{|\nabla c|^2}{2}\right]\dx.
		\end{align}
		Collecting \eqref{eqn-1423-1}, \eqref{eqn-1423-2}, and \eqref{eqn-1423-3}, and remembering that $c_t+u\cdot\nabla c=\Delta c-c+n$, we arrive at
		\begin{align}\label{eqn-1410-1}
			&\ddt\mathscr{E}_R(t)
			+\intr\zeta_R^2\left[\frac{|\nabla n-n\nabla c|^2}{1+n}+|\Delta c-c+n|^2\right]\dx\nonumber\\
			&=\intr\zeta_R^2\frac{(\nabla n-n\nabla c)\cdot\nabla c}{1+n}\dx
			-\intr\zeta_R^2\nabla c\cdot(\nabla u\cdot\nabla c)\dx\nonumber\\
			&\quad+2\intr\zeta_R(u\cdot\nabla\zeta_R)
			\left[(1+n)\log(1+n)-n-nc+\frac{c^2}{2}+\frac{|\nabla c|^2}{2}\right]\dx\nonumber\\
			&\quad-2\intr\zeta_R\big(\log(1+n)-c\big)\nabla\zeta_R\cdot(\nabla n-n\nabla c)\dx-2\intr\zeta_R(\Delta c-c+n)\nabla\zeta_R\cdot\nabla c\dx.
		\end{align}

		Since \eqref{eqn-regularity of local classical solutions} and standard semigroups technique guarantees that, for each $0<a<T$,
		\begin{align}\label{eqn-1402-2}
			n,\nabla c\in C([a,T];H^1(\RR)),\quad
			\nabla n-n\nabla c,\ \Delta c-c+n\in C([a,T];L^2(\RR)),
		\end{align}
		we apply \eqref{eqn-cutoff bounds}, \eqref{eqn-uniform tails} to see that there exist $C_1,C_2,C_3>0$ such that
		\begin{align*}
			&2\left|\intr\zeta_R(u\cdot\nabla\zeta_R)\left[(1+n)\log(1+n)-n-nc+\frac{c^2}{2}+\frac{|\nabla c|^2}{2}\right]\dx\right|\\
			&\quad\le C_1\|u\|_{L^2(A_R)}\left(\|n\|_{L^4(\RR)}^2+\|c\|_{L^4(\RR)}^2+\|\nabla c\|_{L^4(\RR)}^2\right)\to 0,\quad\text{as }R\to\infty,
		\end{align*}
		and
		\begin{align*}
			&2\left|\intr\zeta_R\big(\log(1+n)-c\big)\nabla\zeta_R\cdot(\nabla n-n\nabla c)\dx\right|\\
			&\quad\le C_2\big(\|n\|_{L^2(A_R)}+\|c\|_{L^2(A_R)}\big)
			\|\nabla n-n\nabla c\|_{L^2(\RR)}\to 0,\quad\text{as }R\to\infty,
		\end{align*}
		as well as
		\begin{align*}
			&2\left|\intr\zeta_R(\Delta c-c+n)\nabla\zeta_R\cdot\nabla c\dx\right|\\
			&\quad\le C_3\|\nabla c\|_{L^2(A_R)}\|\Delta c-c+n\|_{L^2(\RR)}\to 0,\quad\text{as }R\to\infty.
		\end{align*}
		Furthermore, note that H\"older's inequality and \eqref{eqn-1402-2} ensure that
		\begin{align*}
			\intr\frac{|(\nabla n-n\nabla c)\cdot\nabla c|}{1+n}\dx
			&\le\|\nabla n-n\nabla c\|_{L^2(\RR)}\|\nabla c\|_{L^2(\RR)}<\infty,\\
			\intr|\nabla c\cdot(\nabla u\cdot\nabla c)|\dx
			&\le\|\nabla u\|_{L^2(\RR)}\|\nabla c\|_{L^4(\RR)}^2<\infty,
		\end{align*}
		and we have from the Lebesgue's dominated convergence theorem that $\mathscr{E}_R(t)\to\mathscr{E}(t)$ for each $t\in[0,T]$. Therefore, integrating the identity \eqref{eqn-1410-1} over $(a,t)$, and letting $R\to\infty$, we obtain
		\begin{align*}
			&\mathscr{E}(t)-\mathscr{E}(a)
			+\int_a^t\intr\left[\frac{|\nabla n-n\nabla c|^2}{1+n}+|\Delta c-c+n|^2\right]\dx\,\mathrm ds\\
			&=\int_a^t\intr\frac{(\nabla n-n\nabla c)\cdot\nabla c}{1+n}\dx\,\mathrm ds
			-\int_a^t\intr\nabla c\cdot(\nabla u\cdot\nabla c)\dx\,\mathrm ds.
		\end{align*}
		This leads to \eqref{eqn-evolution of chemotactic free energy} since these integrals is continuous from $[a,T]$ into $L^1(\RR)$ and $a,T$ are arbitrary.
	\end{proof}

    \subsection{Coercivity of the chemotactic free energy from Trudinger-Moser's inequality}
	We first recall the following sharp Trudinger-Moser type inequality in unbounded domain (\cite[Theorem~1.1, (1.3)]{Ruf05}).
    \begin{lemma}\label{lem-ruf}
        There is a universal constant $C>0$ such that
        \begin{align}\label{eqn-a.1}
            \intr\big(e^{4\pi v^2}-1\big)\dx\le C
        \end{align}
        for all $v\in W^{1,2}(\RR)$ with $\intr\big(|\nabla v|^2+v^2\big)\dx\le1$.
    \end{lemma}

    \begin{lemma}\label{lem-coercivity of chemotaxis energy}
        Assume \eqref{eqn-initial mass condition-subcritical}. There exist $M,\gamma>0$ depending only on $m$ such that for $0\le t<T_{\max}$,
        \begin{align}\label{eqn-coercivity of chemotaxis energy}
            M+\mathscr E(t)\ge1+\gamma\left(\intr[(1+n)\log(1+n)-n]\dx+\|c\|_{W^{1,2}(\RR)}^2\right).
        \end{align}
    \end{lemma}

    \begin{proof}
        Fix $t\in[0,T_{\max})$. Without loss of generality, we assume that $\|c\|_{W^{1,2}(\RR)}>0$. By \eqref{eqn-cutoff bounds} we have
        \begin{align}\label{eqn-1240-1}
            \|\zeta_R c-c\|_{W^{1,2}(\RR)}\le\|c\|_{W^{1,2}(\RR\setminus B_R)}+\|\xi'\|_{L^\infty(\mathbb R)}\|c\|_{L^2(A_R)}\to0\quad\text{as }R\to\infty.
        \end{align}
        Thus for all sufficiently large $R$ we can apply Lemma~\ref{lem-ruf} to $\frac{\zeta_R c}{\|\zeta_R c\|_{W^{1,2}(\RR)}}$. Thanks to Fatou's lemma and \eqref{eqn-1240-1} we obtain $C_1>0$ such that
        \begin{align}\label{eqn-1228-1}
            \intr\left[\exp\left(\frac{4\pi c^2}{\|c\|_{W^{1,2}(\RR)}^2}\right)-1\right]\dx
            \le\liminf_{R\to\infty}\intr\left[\exp\left(\frac{4\pi\zeta_R^2c^2}{\|\zeta_R c\|_{W^{1,2}(\RR)}^2}\right)-1\right]\dx
            \le C_1.
        \end{align}
        
        Note that for $z\ge0$ the fact that $\frac{\mathrm{d}}{\mathrm{d}s}(sz-(1+s)\log(1+s)+s)=z-\log(1+s)$ entails that $\max_{s\ge 0}(sz-(1+s)\log(1+s)+s)=e^z-1-z$. Hence, we have
        \begin{align}\label{eqn-1249-1}
            nz\le (1+n)\log(1+n)-n+e^z-1-z
            \le (1+n)\log(1+n)-n+e^z-1.
        \end{align}
        Taking $z=\frac{4\pi c^2}{\|c\|_{W^{1,2}(\RR)}^2}$, we deduce from \eqref{eqn-1228-1} and \eqref{eqn-1249-1} that
        \begin{align}\label{eqn-1249-2}
            \intr nc^2\dx\le\frac{\|c\|_{W^{1,2}(\RR)}^2}{4\pi}
            \left(\intr[(1+n)\log(1+n)-n]\dx+C_1\right).
        \end{align}
        Using the H\"older inequality, \eqref{eqn-mass conservation} and \eqref{eqn-1249-2} we obtain 
        \begin{align*}
            \intr nc\dx
            &\le\left(\intr n\dx\right)^{\frac{1}{2}}\left(\intr nc^2\dx\right)^{\frac{1}{2}}\nonumber\\
            &\le 2\sqrt{\frac{m}{8\pi}}
            \frac{\|c\|_{W^{1,2}(\RR)}}{\sqrt{2}}
            \left(\intr[(1+n)\log(1+n)-n]\dx+C_1\right)^{\frac{1}{2}},
        \end{align*}
        which shows that
        \begin{align*}
            \intr nc\dx
            \le\sqrt{\frac{m}{8\pi}}
            \left(\intr[(1+n)\log(1+n)-n]\dx+C_1+\frac{1}{2}\|c\|_{W^{1,2}(\RR)}^2\right).
        \end{align*}
        Recalling \eqref{eqn-def of E}, we thus conclude that
        \begin{align}\label{eqn-1351-3}
            &\mathscr E(t)+C_1\sqrt{\frac{m}{8\pi}}\nonumber\\
            &\quad\ge\left(1-\sqrt{\frac{m}{8\pi}}\right)
            \left(\intr[(1+n)\log(1+n)-n]\dx+\frac{1}{2}\|c\|_{W^{1,2}(\RR)}^2\right).
        \end{align}
        Finally, taking $M=1+C_1\sqrt{\frac{m}{8\pi}}$ and $\gamma=\frac{1}{2}\left(1-\sqrt{\frac{m}{8\pi}}\right)>0$, we achieve \eqref{eqn-coercivity of chemotaxis energy}.
    \end{proof}

\subsection{An \texorpdfstring{$L^2(\RR)$}{L2} estimate for the density}

We adapt the proof of \cite[Lemma~3.4]{DWZ26} to establish the following result.
\begin{lemma}\label{lem:sub-shift-gradient}
    Suppose that $0<m<8\pi$. There exists $C=C(m)>0$ such that for all $k\ge1$ and $t\in(0,T_{\max})$,
    \begin{align}\label{eq:sub-shift-gradient}
        \|\nabla(n+k)^{\frac{1}{4}}\|_{L^2(\RR)}^2
        &\le C k^{-\frac{1}{2}}\intr\frac{|\nabla n-n\nabla c|^2}{1+n}\dx+C\|\Delta c-c+n\|_{L^2(\RR)}+C\sqrt{k}.
    \end{align}
\end{lemma}

\begin{proof}
    Fix $t\in(0,T_{\max})$ and $k\ge1$. Proposition \ref{prop-local existence} and semigroups estimates ensures that $n\in W^{1,2}(\RR)\cap L^\infty(\RR)$ and $c\in W^{2,2}(\RR)$.  We first note that for $s\ge0$,
    \begin{align}\label{eqn-primitive derivative}
        h(s):=\int_0^s\frac{r}{4(r+k)^{\frac{3}{2}}}\,\mathrm dr
        =\frac{(\sqrt{s+k}-\sqrt{k})^2}{2\sqrt{s+k}},\quad
        0\le h'(s)\le\frac{1}{4\sqrt{k}}.
    \end{align}
    Since $\sqrt{s+k}-\sqrt{k}\le\sqrt{s}$ we have
    \begin{align}\label{eqn-primitive bound}
        0\le h(s)\le\frac{\sqrt{s+k}-\sqrt{k}}{2}\le\frac{\sqrt{s}}{2},\quad
        \|h(n)\|_{L^2(\RR)}\le\frac{\sqrt m}{2}
    \end{align}
    where we used \eqref{eqn-mass conservation}. With $\zeta_R$ as in \eqref{eqn-def of cutoff xiR}, we use $\nabla(n+k)^{\frac{1}{4}}=\frac{1}{4}(n+k)^{-\frac{3}{4}}\nabla n$ and integrate the term containing the primitive by parts to find
    \begin{align*}
        4\intr\zeta_R^2|\nabla(n+k)^{\frac{1}{4}}|^2\dx
        &=\frac{1}{4}\intr\zeta_R^2\frac{\nabla n\cdot(\nabla n-n\nabla c)}{(n+k)^{\frac{3}{2}}}\dx
        +\intr\zeta_R^2\nabla h(n)\cdot\nabla c\dx\\
        &=\intr\zeta_R^2\frac{(\nabla n-n\nabla c)\cdot\nabla(n+k)^{\frac{1}{4}}}{(n+k)^{\frac{3}{4}}}\dx\\
        &\quad-\intr\zeta_R^2h(n)\Delta c\dx
        -2\intr\zeta_R h(n)\nabla\zeta_R\cdot\nabla c\dx.
    \end{align*}
    By \eqref{eqn-cutoff bounds} and \eqref{eqn-primitive bound}, we can estimate
    \begin{align*}
        2\left|\intr\zeta_R h(n)\nabla\zeta_R\cdot\nabla c\dx\right|
        \le\|\xi'\|_{L^\infty(\mathbb R)}
        \|n\|_{L^1(A_R)}^{\frac{1}{2}}\|\nabla c\|_{L^2(\RR)}\to0
        \quad\text{as }R\to\infty.
    \end{align*}
    Since $\nabla(n+k)^{\frac{1}{4}},\nabla n-n\nabla c,h(n),\Delta c\in L^2(\RR)$, we let $R\to\infty$ to see that
    \begin{align}
    	4\intr|\nabla(n+k)^{\frac{1}{4}}|^2\dx=\intr\frac{(\nabla n-n\nabla c)\cdot\nabla(n+k)^{\frac{1}{4}}}{(n+k)^{\frac{3}{4}}}\dx-\intr h(n)\Delta c\dx.
    \end{align}
    Noticing that for $k\ge1$ and $c\ge0$ we have $\frac{1+n}{(n+k)^{\frac{3}{2}}}\le\frac{1}{\sqrt{n+k}}\le\frac{1}{\sqrt{k}}$, and
    \begin{align*}
        -\intr h(n)\Delta c\dx&=-\intr h(n)(\Delta c-c+n)\dx-\intr h(n)c\dx+\intr h(n)n\dx\\
        &\le\frac{\sqrt m}{2}\|\Delta c-c+n\|_{L^2(\RR)}+\frac{1}{2}\intr n^{\frac{3}{2}}\dx,
    \end{align*}
    applying the Cauchy-Schwarz inequality, we obtain
    \begin{align}\label{eqn-1508-1}
        4\intr|\nabla(n+k)^{\frac{1}{4}}|^2\dx
        &\le k^{-\frac{1}{4}}\left(\intr\frac{|\nabla n-n\nabla c|^2}{1+n}\dx\right)^{\frac{1}{2}}
        \|\nabla(n+k)^{\frac{1}{4}}\|_{L^2(\RR)}\nonumber\\
        &\quad+\frac{\sqrt m}{2}\|\Delta c-c+n\|_{L^2(\RR)}
        +\frac{1}{2}\intr n^{\frac{3}{2}}\dx.
    \end{align}

    To absorb the last term $\intr n^{\frac{3}{2}}\dx$ in \eqref{eqn-1508-1}, we choose
    \begin{align}\label{eqn-rho choice}
        \rho:=\sqrt{\frac{8\pi}{m}}>1,
    \end{align}
    so that
    \begin{align}\label{eqn-1520-1}
        4-\frac{\rho m}{2\pi}=4\left(1-\sqrt{\frac{m}{8\pi}}\right)>0.
    \end{align}
    Note that if $s\ge(1-\rho^{-\frac{1}{6}})^{-4}k$, then $(s+k)^{\frac{1}{4}}-k^{\frac{1}{4}}\ge s^{\frac{1}{4}}-k^{\frac{1}{4}}\ge\rho^{-\frac{1}{6}}s^{\frac{1}{4}}$; while for $0\le s<(1-\rho^{-\frac{1}{6}})^{-4}k$ we have $s^{\frac{3}{2}}\le(1-\rho^{-\frac{1}{6}})^{-2}\sqrt{k}\,s$. Using \eqref{eqn-mass conservation} and choosing $C_1=\frac{m}{2}(1-\rho^{-\frac{1}{6}})^{-2}$, we find
    \begin{align}\label{eqn-1507-1}
        \frac{1}{2}\intr n^{\frac{3}{2}}\dx
        \le\frac{\rho}{2}\intr\big[(n+k)^{\frac{1}{4}}-k^{\frac{1}{4}}\big]^6\dx+C_1\sqrt{k}.
    \end{align}
    We now recall the sharp planar Gagliardo-Nirenberg inequality of Del Pino and Dolbeault (see \cite[Theorem~1, $d=2$, $p=3$]{DPD02} or \cite[(1.8)]{CF13}),
    \begin{align}\label{eqn-gn inequality}
        \intr |f|^6\dx\le\frac{1}{\pi}\left(\intr |f|^4\dx\right)\left(\intr|\nabla f|^2\dx\right) \quad\text{for all }f\in W^{1,2}(\RR).
    \end{align}
    Let $\varphi:=(n+k)^{\frac{1}{4}}-k^{\frac{1}{4}}$, which satisfies $0\le\varphi\le\min\left\{n^{\frac{1}{4}},\frac{1}{4}k^{-\frac{3}{4}}n\right\}$, $\varphi\in W^{1,2}(\RR)$ and $\intr \varphi^4\dx\le\intr n\dx=m$. In view of \eqref{eqn-1507-1}, we apply \eqref{eqn-gn inequality} to $\varphi$ to obtain
    \begin{align}\label{eqn-1518-1}
        \frac{1}{2}\intr n^{\frac{3}{2}}\dx
        \le\frac{\rho m}{2\pi}\intr|\nabla(n+k)^{\frac{1}{4}}|^2\dx+C_1\sqrt{k}.
    \end{align}
    Furthermore, applying Young's inequality, we obtain
    \begin{align*}
        &k^{-\frac{1}{4}}\left(\intr\frac{|\nabla n-n\nabla c|^2}{1+n}\dx\right)^{\frac{1}{2}}
        \|\nabla(n+k)^{\frac{1}{4}}\|_{L^2(\RR)}\\
        &\quad\le\left(1-\sqrt{\frac{m}{8\pi}}\right)\intr|\nabla(n+k)^{\frac{1}{4}}|^2\dx
        +C_2 k^{-\frac{1}{2}}\intr\frac{|\nabla n-n\nabla c|^2}{1+n}\dx,
    \end{align*}
    where $C_2=\big[4(1-\sqrt{\frac{m}{8\pi}})\big]^{-1}$. Combining this bound with \eqref{eqn-1508-1}, \eqref{eqn-1520-1} and \eqref{eqn-1518-1}, we deduce
    \begin{align*}
        &3\left(1-\sqrt{\frac{m}{8\pi}}\right)\intr|\nabla(n+k)^{\frac{1}{4}}|^2\dx\\
        &\quad\le C_2 k^{-\frac{1}{2}}\intr\frac{|\nabla n-n\nabla c|^2}{1+n}\dx
        +\frac{\sqrt m}{2}\|\Delta c-c+n\|_{L^2(\RR)}+C_1\sqrt{k},
    \end{align*}
    which implies \eqref{eq:sub-shift-gradient} is valid after selecting $C:=\frac{\max\big\{C_1,C_2,\frac{\sqrt m}{2}\big\}}{3\left(1-\sqrt{\frac{m}{8\pi}}\right)}$.
\end{proof}

\begin{lemma}\label{lem-nL2cW12 estimate}
    Suppose that \eqref{eqn-initial mass condition-subcritical} holds. Then there exists $C=C(m)>0$ such that for all $t\in(0,T_{\max})$,
    \begin{align}\label{eqn-nL2cW12 estimate}
        &\|n(\cdot,t)\|_{L^2(\RR)}^2+\|c(\cdot,t)\|_{W^{1,2}(\RR)}^2+\|D^2c(\cdot,t)\|_{L^2(\RR)}^2\nonumber\\
        &\quad\le C\left(1+\intr\frac{|\nabla n-n\nabla c|^2}{1+n}\dx
        +\intr|\Delta c-c+n|^2\dx\right).
    \end{align}
\end{lemma}

\begin{proof}
    Fix $t\in(0,T_{\max})$. As in \cite[Lemma~3.5]{DWZ26}, we set $k=\kappa\|n\|_{L^2(\RR)}^2$ and choose $\kappa>0$ below. If $k<1$, then $\|n\|_{L^2(\RR)}^2<\kappa^{-1}$. For $k\ge1$ we apply Lemma~\ref{lem:sub-shift-gradient} to obtain
    \begin{align}\label{eqn-1005-1}
        \|\nabla(n+k)^{\frac{1}{4}}\|_{L^2(\RR)}^2
        &\le\frac{C_1}{\sqrt\kappa\|n\|_{L^2(\RR)}}\intr\frac{|\nabla n-n\nabla c|^2}{1+n}\dx\nonumber\\
        &\quad+C_1\|\Delta c-c+n\|_{L^2(\RR)}+C_1\sqrt\kappa\|n\|_{L^2(\RR)}
    \end{align}
    with $C_1=C_1(m)>0$ independent of $\kappa$ and $t$.

    We now employ the Gagliardo-Nirenberg inequality to fix $C_2>0$ such that
    \begin{align}\label{eqn-0947-1}
        \|f\|_{L^8(\RR)}^8\le C_2\|\nabla f\|_{L^2(\RR)}^4\|f\|_{L^4(\RR)}^4
        \quad\text{for all }f\in W^{1,2}(\RR).
    \end{align}
    For $s\ge16k$ we have $(s+k)^{\frac{1}{4}}-k^{\frac{1}{4}}\ge\frac{1}{2}s^{\frac{1}{4}}$, whereas $s^2\le16ks$ for $0\le s<16k$. We apply \eqref{eqn-0947-1} to $f=(n+k)^{\frac{1}{4}}-k^{\frac{1}{4}}$. Since $\intr f^4\dx\le m$, we find
    \begin{align}\label{eqn-1003-1}
        \|n\|_{L^2(\RR)}^2
        &\le2^8\intr\big[(n+k)^{\frac{1}{4}}-k^{\frac{1}{4}}\big]^8\dx+16km\nonumber\\
        &\le C_3\|\nabla(n+k)^{\frac{1}{4}}\|_{L^2(\RR)}^4+C_3\kappa\|n\|_{L^2(\RR)}^2
    \end{align}
    with $C_3=m\max\{2^8C_2,16\}$. With these at hand, we take
    \[
        \kappa=\min\left\{1,\frac{1}{2C_3},\frac{1}{8C_1^2C_3}\right\}.
    \]
    For $k\ge1$ we then have $C_3\kappa\le\frac{1}{2}$ and $C_1\sqrt{2C_3\kappa}\le\frac{1}{2}$. Hence by \eqref{eqn-1003-1} we obtain
    \begin{align*}
        \|n\|_{L^2(\RR)}
        &\le\sqrt{2C_3}\|\nabla(n+k)^{\frac{1}{4}}\|_{L^2(\RR)}^2,\\
        C_1\sqrt{\kappa}\|n\|_{L^2(\RR)}
        &\le\frac{1}{2}\|\nabla(n+k)^{\frac{1}{4}}\|_{L^2(\RR)}^2.
    \end{align*}
    Hence, we have from \eqref{eqn-1005-1} that for $k\ge1$,
    \begin{align*}
        \|n\|_{L^2(\RR)}^2
        &\le\frac{C_4}{\sqrt{\kappa}}\intr\frac{|\nabla n-n\nabla c|^2}{1+n}\dx
        +C_4\|n\|_{L^2(\RR)}\|\Delta c-c+n\|_{L^2(\RR)}\\
        &\le\frac{C_4}{\sqrt{\kappa}}\intr\frac{|\nabla n-n\nabla c|^2}{1+n}\dx
        +\frac{1}{2}\|n\|_{L^2(\RR)}^2+\frac{C_4^2}{2}\|\Delta c-c+n\|_{L^2(\RR)}^2,
    \end{align*}
    where $C_4:=2C_1\sqrt{2C_3}$. To include the case $k<1$ we take $C_5=\max\{\kappa^{-1},2C_4\kappa^{-\frac{1}{2}},C_4^2\}$ and obtain
    \begin{align}\label{eqn-1125-1}
        \|n\|_{L^2(\RR)}^2\le C_5\left(1+\intr\frac{|\nabla n-n\nabla c|^2}{1+n}\dx
        +\intr|\Delta c-c+n|^2\dx\right).
    \end{align}
    Finally, using $(1-\Delta)c=n-(\Delta c-c+n)$ and the elliptic regularity theory, one deduces
    \begin{align*}
        \|c\|_{W^{1,2}(\RR)}^2+\|D^2c\|_{L^2(\RR)}^2
        &\le\|(1-\Delta)c\|_{L^2(\RR)}^2\\
        &\le2\|n\|_{L^2(\RR)}^2+2\|\Delta c-c+n\|_{L^2(\RR)}^2.
    \end{align*}
    Combining this with \eqref{eqn-1125-1}, we obtain \eqref{eqn-nL2cW12 estimate}.
\end{proof}

    \subsection{The Navier-Stokes kinetic energy and the logarithmic force estimate}

    \begin{lemma}\label{lem-evolution of u}
        There exists $C>0$ depending only on $m$ and $\|\nabla\phi\|_{L^\infty(\RR)}$ such that for $0<t<T_{\max}$,
        \begin{align}\label{eqn-evolution of u}
            \ddt\|u\|_{L^2(\RR)}^2+\|\nabla u\|_{L^2(\RR)}^2
            \le\|u\|_{L^2(\RR)}^2+C\left[1+\log\left(1+\|n\|_{L^2(\RR)}^2\right)\right].
        \end{align}
    \end{lemma}

    \begin{proof}
        Fix $0<a<t<T<T_{\max}$. We test the velocity equation with $\zeta_R^2u$ and integrate by parts to obtain
        \begin{align}\label{eqn-1514-1}
            &\frac{1}{2}\ddt\intr\zeta_R^2|u|^2\dx+\intr\zeta_R^2|\nabla u|^2\dx-\intr\zeta_R^2 n\nabla\phi\cdot u\dx\nonumber\\
            &\quad=\frac{1}{2}\intr |u|^2\Delta(\zeta_R^2)\dx
            +\intr\zeta_R|u|^2u\cdot\nabla\zeta_R\dx
            -\intr(\zeta_R^2-1)u\cdot\nabla p\dx.
        \end{align}
        Note that Proposition \ref{prop-local existence}, \eqref{eqn-cutoff bounds} and \eqref{eqn-uniform tails} enable us to find $C_1>0$ such that for $t\in[a,T]$,
        \begin{align*}
        	&\frac{1}{2}\intr |u|^2\Delta(\zeta_R^2)\dx
        	+\intr\zeta_R|u|^2u\cdot\nabla\zeta_R\dx
        	-\intr(\zeta_R^2-1)u\cdot\nabla p\dx\\
            &C_1\|u\|_{L^2(A_R)}^2+C_1\|u\|_{L^2(A_R)}\|u\|_{L^4(\RR)}^2
            +\|u\|_{L^4(\RR\setminus B_R)}\|\nabla p\|_{L^{\frac{4}{3}}(\RR)}\to 0\quad\text{as }R\to\infty.
        \end{align*}
        We therefore integrate \eqref{eqn-1514-1} from $a$ to $t$ and let $R\to\infty$ and $a\searrow0$ to obtain
        \[
            \|u(t)\|_{L^2(\RR)}^2+2\int_0^t\|\nabla u(s)\|_{L^2(\RR)}^2\,\dd s
            =\|u_0\|_{L^2(\RR)}^2+2\int_0^t\intr n\nabla\phi\cdot u\dx\,\dd s.
        \]
        Furthermore, we see that
        \begin{align}\label{eqn-1340-1}
            \ddt\|u\|_{L^2(\RR)}^2+2\|\nabla u\|_{L^2(\RR)}^2
            &=2\intr n\nabla\phi\cdot u\dx\nonumber\\
            &\le2\|n\nabla\phi\|_{H^{-1}(\RR)}\|u\|_{W^{1,2}(\RR)}\nonumber\\
            &\le\|n\nabla\phi\|_{H^{-1}(\RR)}^2+\|u\|_{L^2(\RR)}^2+\|\nabla u\|_{L^2(\RR)}^2.
        \end{align}

        Letting $\widehat f(\xi)=\frac{1}{2\pi}\intr e^{-ix\cdot\xi}f(x)\dx$ we first obtain
        \begin{align*}
            |\widehat{n\nabla\phi}(\xi)|
            \le\frac{1}{2\pi}\intr n|\nabla\phi|\dx
            \le\frac{m}{2\pi}\|\nabla\phi\|_{L^\infty(\RR)}.
        \end{align*}
        Denoting $\Lambda=\|n\|_{L^2(\RR)}$ we infer from Plancherel's identity that
        \begin{align}\label{eqn-1332-2}
            \|n\nabla\phi\|_{H^{-1}(\RR)}^2
            &=\left(\int_{|\xi|\le\Lambda}+\int_{|\xi|>\Lambda}\right)
              \frac{|\widehat{n\nabla\phi}(\xi)|^2}{1+|\xi|^2}\,\dd\xi\nonumber\\
            &\le\frac{m^2}{2\pi}\|\nabla\phi\|_{L^\infty(\RR)}^2
             \int_0^\Lambda\frac{r}{1+r^2}\,\dd r
             +\frac{\|n\nabla\phi\|_{L^2(\RR)}^2}{1+\Lambda^2}\nonumber\\
            &\le\|\nabla\phi\|_{L^\infty(\RR)}^2
            \left[\frac{m^2}{4\pi}\log(1+\Lambda^2)+\frac{\Lambda^2}{1+\Lambda^2}\right].
        \end{align}
        Substituting \eqref{eqn-1332-2} into \eqref{eqn-1340-1}, we obtain \eqref{eqn-evolution of u}.
    \end{proof}

    \subsection{Coupling the two energy estimates}

    For $0<t<T_{\max}$ we write
    \[
        \mathscr D(t):=\intr\left[\frac{|\nabla n-n\nabla c|^2}{1+n}+|\Delta c-c+n|^2\right]\dx,\quad
        \mathscr L(t):=\log(M+\mathscr E(t))+\ell\|u(t)\|_{L^2(\RR)}^2.
    \]
    We fix $M$ as Lemma \ref{lem-coercivity of chemotaxis energy} and choose $\ell>0$ below to absorb the velocity gradient term. By Lemma~\ref{lem:evolution of chemotactic free energy}, \eqref{eqn-coercivity of chemotaxis energy} and \eqref{eqn-regularity of local classical solutions}, we have $\mathscr L\in C([0,T_{\max}))$ with $\mathscr L(0)=\log(M+\mathscr E(0))+\ell\|u_0\|_{L^2(\RR)}^2$.

    \begin{proposition}\label{prop-evolution of coupled energy}
        Assume \eqref{eqn-initial mass condition-subcritical}. We can choose $\ell\ge1$ and $C>0$ such that for $0<t<T_{\max}$,
        \begin{align}\label{eqn-evolution of coupled energy}
            \ddt\mathscr L(t)+\|\nabla u\|_{L^2(\RR)}^2+\frac{\mathscr D(t)}{8(M+\mathscr E(t))}
            \le C(1+\mathscr L(t)).
        \end{align}
    \end{proposition}

    \begin{proof}
        Thanks to \eqref{eqn-coercivity of chemotaxis energy} and Young's inequality, we obtain
        \begin{align}\label{eqn-1458-1}
            \left|\intr\frac{(\nabla n-n\nabla c)\cdot\nabla c}{1+n}\dx\right|
            &\le\frac{1}{2}\intr\frac{|\nabla n-n\nabla c|^2}{1+n}\dx
             +\frac{1}{2}\intr\frac{|\nabla c|^2}{1+n}\dx\nonumber\\
            &\le\frac{\mathscr D}{2}+\frac{M+\mathscr E}{2\gamma}.
        \end{align}
        Combining the Gagliardo-Nirenberg inequality with \eqref{eqn-coercivity of chemotaxis energy} and \eqref{eqn-nL2cW12 estimate}, we find
        \begin{align*}
            \|\nabla c\|_{L^4(\RR)}^2
            &\le C_1\|\nabla c\|_{L^2(\RR)}\|D^2c\|_{L^2(\RR)}\nonumber\\
            &\le C_2(M+\mathscr E)^{\frac{1}{2}}(1+\mathscr D)^{\frac{1}{2}},
        \end{align*}
        which, together with H\"older's inequality and Young's inequality, yields that
        \begin{align}\label{eqn-1501-2}
            \left|\intr\nabla c\cdot(\nabla u\cdot\nabla c)\dx\right|
            &\le\|\nabla u\|_{L^2(\RR)}\|\nabla c\|_{L^4(\RR)}^2\nonumber\\
            &\le C_2\|\nabla u\|_{L^2(\RR)}(M+\mathscr E)^{\frac{1}{2}}(1+\mathscr D)^{\frac{1}{2}}\nonumber\\
            &\le\frac{1+\mathscr D}{4}+C_2^2(M+\mathscr E)\|\nabla u\|_{L^2(\RR)}^2.
        \end{align}
        We insert \eqref{eqn-1458-1} and \eqref{eqn-1501-2} into \eqref{eqn-evolution of chemotactic free energy} and let $C_3:=\frac{1}{2\gamma}+\frac{1}{4}$ to arrive at
        \begin{align*}
        	\ddt(M+\mathscr{E})+\frac{\mathscr{D}}{4}\le C_3(M+\mathscr{E})+C_2^2(M+\mathscr{E})\|\nabla u\|_{\LL}^2,
        \end{align*}
        which shows that
        \begin{align}\label{eqn-1509-1}
            \ddt\log(M+\mathscr E)+\frac{\mathscr D}{4(M+\mathscr E)}
            \le C_3+C_2^2\|\nabla u\|_{L^2(\RR)}^2.
        \end{align}

        We now take $\ell=1+C_2^2$ and add $\ell\times$\eqref{eqn-evolution of u} to \eqref{eqn-1509-1} fo find $C_4\ge1$ such that
        \begin{align}\label{eqn-1543-1}
            \ddt\mathscr L+\|\nabla u\|_{L^2(\RR)}^2+\frac{\mathscr D}{4(M+\mathscr E)}
            \le C_4\left[1+\|u\|_{L^2(\RR)}^2+\log(1+\|n\|_{L^2(\RR)}^2)\right].
        \end{align}
        By \eqref{eqn-nL2cW12 estimate}, we know that there exits $C_5>0$ such that $\|n\|_{L^2(\RR)}^2\le C_5(1+\mathscr D)$, which implies that
        \begin{align}\label{eqn-1543-2}
            \log(1+\|n\|_{L^2(\RR)}^2)
            &\le\log(1+C_5)+\log(1+\mathscr D)\nonumber\\
            &\le\log(1+C_5)+\log(M+\mathscr E)+
            \log\left(1+\frac{\mathscr D}{M+\mathscr E}\right).
        \end{align}
        Notice that for $\xi\ge 0$ we have $C_4\log(1+\xi)\le C_4\log(8C_4)+\frac{\xi}{8}$. Since $\log(M+\mathscr E)+\|u\|_{L^2(\RR)}^2\le\mathscr L$, we deduce \eqref{eqn-evolution of coupled energy} from \eqref{eqn-1543-1} and \eqref{eqn-1543-2}.
    \end{proof}

	\begin{corollary}\label{cor-bounds in llogl w12}
        Assume \eqref{eqn-initial mass condition-subcritical} and $T_{\max}<\infty$. There exists $C>0$ such that
		\begin{align}\label{eqn-1612-2}
			\intr\left[(1+n(x,t))\log(1+n(x,t))-n(x,t)\right]\dx+\|c(\cdot,t)\|_{W^{1,2}(\RR)}^2+\|u(\cdot,t)\|_{\LL}^2\le C
		\end{align}
		for all $t\in(0,T_{\max})$, and
		\begin{align}\label{eqn-1613-2}
			\int_0^{T_{\max}}\left(\|n(\cdot,t)\|_{\LL}^2+\|c(\cdot,t)\|_{W^{2,2}(\RR)}^2+\|\nabla u(\cdot,t)\|_{\LL}^2\right)\dt\le C.
		\end{align}
        In particular, for some $\mathcal C>0$,
		\begin{align}\label{eqn-1644-1}
			\int_0^{T_{\max}}\intr|\nabla c(x,t)|^4\dx\dt\le\mathcal{C}.
		\end{align}
	\end{corollary}

    \begin{proof}
        By Lemma~\ref{lem:evolution of chemotactic free energy}, $\mathscr L$ is continuous at zero and $\mathscr D$ is integrable on $(0,t)$ for $t<T_{\max}$. We use Proposition \ref{prop-evolution of coupled energy} to find $C_1>0$ such that
        \begin{align*}
        	\ddt\mathscr L(t)+\|\nabla u\|_{L^2(\RR)}^2+\frac{\mathscr D(t)}{8(M+\mathscr E(t))}\le C_1(1+\mathscr L(t)).
        \end{align*}
        We integrate this to find
        \begin{align}\label{eqn-1612-1}
            1+\mathscr L(t)+\int_0^t\left[\|\nabla u(s)\|_{L^2(\RR)}^2
            +\frac{\mathscr D(s)}{8(M+\mathscr E(s))}\right]\dd s
            \le e^{C_1T_{\max}}(1+\mathscr L(0))=:C_2.
        \end{align}
        Here we multiplied by $e^{C_1t}$ and used $e^{C_1(t-s)}\ge1$ in the integral. In particular, $1\le M+\mathscr E(t)\le e^{C_2}$ and $\|u(t)\|_{L^2(\RR)}^2\le C_2$. From the coercivity estimate \eqref{eqn-coercivity of chemotaxis energy} we deduce \eqref{eqn-1612-2}. Using the upper bound on $M+\mathscr E$ and monotone convergence, we pass to the limit in \eqref{eqn-1612-1} to obtain
        \begin{align}\label{eqn-1613-1}
            \int_0^{T_{\max}}\left(\mathscr D(t)+\|\nabla u(t)\|_{L^2(\RR)}^2\right)\dt\le8e^{C_2}C_2.
        \end{align}
        We integrate \eqref{eqn-nL2cW12 estimate} in time to obtain \eqref{eqn-1613-2}. Furthermore, since the Gagliardo-Nirenberg inequality provides $C_3>0$ such that
        \[
            \int_0^{T_{\max}}\|\nabla c\|_{L^4(\RR)}^4\dt
            \le C_3\sup_{0<t<T_{\max}}\|\nabla c(t)\|_{L^2(\RR)}^2
            \int_0^{T_{\max}}\|D^2c\|_{L^2(\RR)}^2\dt,
        \]
        we establish \eqref{eqn-1644-1} by \eqref{eqn-1613-2}.
    \end{proof}

\subsection{Proof of Theorem~\ref{th-1}}

\begin{proof}
Let $(n,c,u,p)$ be the maximal classical solution from Proposition~\ref{prop-local existence}. Suppose that $T_{\max}<\infty$. By the blow-up criterion \eqref{eqn-extensibility}, it suffices to show that $\|n(\cdot,t)\|_{L^\infty(\RR)}$ stays bounded as $t\nearrow T_{\max}$. From \eqref{eqn-1612-2}, \eqref{eqn-1613-2} and \eqref{eqn-1644-1} we can choose $C_1>0$ such that
\begin{align}\label{eqn-1617-1}
    &\sup_{0<t<T_{\max}}\big(\|\nabla c(\cdot,t)\|_{L^2(\RR)}^2+\|u(\cdot,t)\|_{L^2(\RR)}^2\big)\nonumber\\
    &\quad+\int_0^{T_{\max}}\big(\|n(\cdot,s)\|_{L^2(\RR)}^2+\|\nabla c(\cdot,s)\|_{L^4(\RR)}^4\big)\,\dd s\le C_1.
\end{align}

\emph{Step 1. Bounds for the density in $L^4(\RR)$ and $L^8(\RR)$.} Fix $q\in\{4,8\}$ and $0<a<t<S<T_{\max}$. With $\zeta_R$ as in \eqref{eqn-def of cutoff xiR}, we test the density equation against $\zeta_R^2n^{q-1}$. Since $\nabla\cdot u=0$, we obtain
\begin{align}\label{1608-1}
    &\frac{1}{q}\frac{\dd}{\dd t}\intr\zeta_R^2 n^q\dx
    +\frac{4(q-1)}{q^2}\intr\zeta_R^2|\nabla n^{\frac{q}{2}}|^2\dx\nonumber\\
    &=\frac{2(q-1)}{q}\intr\zeta_R^2 n^{\frac{q}{2}}\nabla n^{\frac{q}{2}}\cdot\nabla c\dx
    \nonumber\\
    &\quad -2\intr\zeta_R n^{q-1}\nabla\zeta_R\cdot\nabla n\dx+2\intr\zeta_R n^q\nabla\zeta_R\cdot\nabla c\dx+\frac{2}{q}\intr\zeta_R n^q u\cdot\nabla\zeta_R\dx.
\end{align}
In view of \eqref{eqn-regularity of local classical solutions} we have
\begin{align}\label{1610-1}
    n\in C([a,S];W^{1,2}(\RR)\cap L^\infty(\RR)),\quad
    n^{q-1},n^q,\nabla n^{\frac{q}{2}},\nabla c,u\in C([a,S];L^2(\RR)).
\end{align}
Due to \eqref{eqn-cutoff bounds}, H\"older's inequality and \eqref{eqn-uniform tails}, we have $C_2>0$ such that for $t\in[a,S]$,
\begin{align*}
	&-2\intr\zeta_R n^{q-1}\nabla\zeta_R\cdot\nabla n\dx+2\intr\zeta_R n^q\nabla\zeta_R\cdot\nabla c\dx+\frac{2}{q}\intr\zeta_R n^q u\cdot\nabla\zeta_R\dx\nonumber\\
    &\le C_2\|n^{q-1}\|_{L^2(A_R)}\|\nabla n\|_{L^2(\RR)}
    +C_2\|n^q\|_{L^2(A_R)}\big(\|\nabla c\|_{L^2(\RR)}+\|u\|_{L^2(\RR)}\big)\to 0\quad\text{as }R\to\infty.
\end{align*}
Moreover, we have from \eqref{1610-1} that
\[
    \intr n^{\frac{q}{2}}|\nabla n^{\frac{q}{2}}||\nabla c|\dx
    \le \|n\|_{L^\infty(\RR)}^{\frac{q}{2}}\|\nabla n^{\frac{q}{2}}\|_{L^2(\RR)}\|\nabla c\|_{L^2(\RR)}<\infty.
\]
Letting $R\to\infty$, from \eqref{1608-1} we arrive at
\begin{align}\label{eq:global-density-test}
    \frac{1}{q}\frac{\dd}{\dd t}\|n\|_{L^q(\RR)}^q
    +\frac{4(q-1)}{q^2}\|\nabla n^{\frac{q}{2}}\|_{L^2(\RR)}^2
    =\frac{2(q-1)}{q}\intr n^{\frac{q}{2}}\nabla n^{\frac{q}{2}}\cdot\nabla c\dx,
\end{align}
which, together with H\"older's inequality, the Gagliardo-Nirenberg inequality, and Young's inequality, yields $C_3,C_4>0$ such that, for all $t\in[a,S]$,
\begin{align*}
    &\frac{2(q-1)}{q}\left|\intr n^{\frac{q}{2}}\nabla n^{\frac{q}{2}}\cdot\nabla c\dx\right|\\
    &\quad\le\frac{2(q-1)}{q}\|\nabla c\|_{L^4(\RR)}
    \|n^{\frac{q}{2}}\|_{L^4(\RR)}\|\nabla n^{\frac{q}{2}}\|_{L^2(\RR)}\\
    &\quad\le C_3\|\nabla c\|_{L^4(\RR)}
    \|n^{\frac{q}{2}}\|_{L^2(\RR)}^{\frac{1}{2}}
    \|\nabla n^{\frac{q}{2}}\|_{L^2(\RR)}^{\frac{3}{2}}\\
    &\quad\le\frac{2(q-1)}{q^2}\|\nabla n^{\frac{q}{2}}\|_{L^2(\RR)}^2
    +C_4\|\nabla c\|_{L^4(\RR)}^4\|n\|_{L^q(\RR)}^q.
\end{align*}
Utilizing \eqref{eqn-1617-1} we insert this estimate into \eqref{eq:global-density-test} and apply Gronwall's inequality to obtain
\begin{align*}
    \|n(\cdot,t)\|_{L^q(\RR)}^q
    &\le\|n(\cdot,a)\|_{L^q(\RR)}^q
    \exp\left(qC_4\int_a^t\|\nabla c(\cdot,s)\|_{L^4(\RR)}^4\,\dd s\right)
    \le\|n(\cdot,a)\|_{L^q(\RR)}^q e^{qC_4C_1}.
\end{align*}
Noticing that $\|n(\cdot,a)-n_0\|_{L^q(\RR)}^q\le\|n(\cdot,a)-n_0\|_{L^\infty(\RR)}^{q-1}\|n(\cdot,a)-n_0\|_{L^1(\RR)}\to0$ as $a\searrow0$, we conclude that if $T_{\max}<\infty$, there exists $C_5>0$ such that
\begin{align}\label{eq:global-density}
    \|n(\cdot,t)\|_{L^4(\RR)}+\|n(\cdot,t)\|_{L^8(\RR)}\le C_5\quad\text{for all }t\in(0,T_{\max}).
\end{align}

\emph{Step 2. Bounds for the velocity and the signal gradient.} Letting $\omega=\partial_1u_2-\partial_2u_1$, we first take curl on the both side of the Navier-Stokes equation to see that
\[
	\omega_t=\Delta\omega-u\cdot\nabla\omega+\partial_1(n\partial_2\phi)-\partial_2(n\partial_1\phi).
\]
Denoting $\nabla^\perp=(-\partial_2,\partial_1)$, we obtain
\begin{align*}
	&\frac{1}{2}\frac{\mathrm d}{\mathrm dt}\intr\zeta_R^2\omega^2\dx+\intr\zeta_R^2|\nabla\omega|^2\dx\\
	&=\frac{1}{2}\intr\omega^2\Delta(\zeta_R^2)\dx+\intr\zeta_R\omega^2u\cdot\nabla\zeta_R\dx
	-\intr n\nabla\phi\cdot\nabla^\perp(\zeta_R^2\omega)\dx.
\end{align*}
For fixed $T<T_{\max}$ it follows from \eqref{eqn-regularity of local classical solutions} that
\[
\sup_{0\le s\le T}\big(\|u(\cdot,s)\|_{L^4(\RR)}+\|\omega(\cdot,s)\|_{L^2(\RR)}\big)<\infty.
\]
Using the embedding $W^{1,2}(\RR)\hookrightarrow L^4(\RR)$ and \eqref{eqn-uniform tails} we there exist $C_4,C_5>0$ such that
\begin{align*}
	\left|\intr\zeta_R\omega^2u\cdot\nabla\zeta_R\dx\right|
	&\le C_4\|u\|_{L^4(\RR)}\|\omega\|_{L^2(A_R)}\|\zeta_R\omega\|_{L^4(\RR)}\\
	&\le C_5(T)\|\omega\|_{L^2(A_R)}
	\big(1+\|\zeta_R\nabla\omega\|_{L^2(\RR)}\big)\\
	&\le\frac{1}{4}\intr\zeta_R^2|\nabla\omega|^2\dx+o_R(1)\quad\text{as }R\to\infty.
\end{align*}
Meanwhile, for $0\le s\le T$,
\begin{align*}
	\left|\intr n\nabla\phi\cdot\nabla^\perp(\zeta_R^2\omega)\dx\right|
	&\le\|n\nabla\phi\|_{L^2(\RR)}\big(\|\zeta_R\nabla\omega\|_{L^2(\RR)}
	+2\|\omega\nabla\zeta_R\|_{L^2(\RR)}\big)\\
	&\le\frac{1}{4}\intr\zeta_R^2|\nabla\omega|^2\dx+\|n\nabla\phi\|_{L^2(\RR)}^2+o_R(1)\quad\text{as }R\to\infty.
\end{align*}
Moreover, there exists $C_6>0$ such that $\left|\intr\omega^2\Delta(\zeta_R^2)\dx\right|\le C_6\|\omega\|_{L^2(A_R)}^2\to 0$ as $R\to\infty$. Combining these, we find
\[
\frac{\mathrm d}{\mathrm dt}\intr\zeta_R^2\omega^2\dx
+\intr\zeta_R^2|\nabla\omega|^2\dx\le2\|n\nabla\phi\|_{L^2(\RR)}^2+o_R(1)\quad\text{as }R\to\infty,
\]
which implies that
\begin{align}\label{eqn-vorticity-global}
	\|\nabla u(t)\|_{L^2(\RR)}^2+\int_0^t\|\Delta u(s)\|_{L^2(\RR)}^2\,\dd s
	\le\|\nabla u_0\|_{L^2(\RR)}^2+2\int_0^t\|n(s)\nabla\phi\|_{L^2(\RR)}^2\,\dd s.
\end{align}
Therefore, from \eqref{eqn-vorticity-global} and \eqref{eqn-1613-2}, we know that for all $0<t<T_{\max}$,
\begin{align}\label{eq:global-vorticity}
    \|\nabla u(\cdot,t)\|_{L^2(\RR)}^2
    &\le\|\nabla u_0\|_{L^2(\RR)}^2+2\|\nabla\phi\|_{L^\infty(\RR)}^2
    \int_0^t\|n(\cdot,s)\|_{L^2(\RR)}^2\,\dd s\nonumber\\
    &\le\|\nabla u_0\|_{L^2(\RR)}^2+2C_1\|\nabla\phi\|_{L^\infty(\RR)}^2.
\end{align}
Combining \eqref{eq:global-vorticity}, \eqref{eqn-1612-2} and the embedding $W^{1,2}(\RR)\hookrightarrow L^4(\RR)\cap L^8(\RR)$, we obtain $C_6>0$ such that
\begin{align}\label{eq:global-velocity}
    \sup_{0<t<T_{\max}}\big(\|u(\cdot,t)\|_{L^4(\RR)}+\|u(\cdot,t)\|_{L^8(\RR)}\big)\le C_6.
\end{align}
In particular, we have
\[
    \|u\cdot\nabla c\|_{L^{\frac{8}{5}}(\RR)}
    \le\|u\|_{L^8(\RR)}\|\nabla c\|_{L^2(\RR)}\le C_6\sqrt{C_1}.
\]
We now use the smooth property of the Neumann heat semigroups to fix $C_7>0$ such that
\begin{align}\label{eq:global-heat}
    \|\nabla e^{\tau\Delta}f\|_{L^4(\RR)}
    \le C_7\tau^{-\frac{1}{2}-\frac{1}{r}+\frac{1}{4}}\|f\|_{L^r(\RR)}
    \quad\text{for }\tau>0,
\end{align}
where $r=4$ or $\frac{8}{5}$. We hence apply \eqref{eq:global-heat}, \eqref{eq:global-density} and the Duhamel formula to see that
\begin{align}
    \|\nabla c(\cdot,t)\|_{L^4(\RR)}
    &\le\|\nabla c_0\|_{L^4(\RR)}+C_7\int_0^t(t-s)^{-\frac{1}{2}}\|n(\cdot,s)\|_{L^4(\RR)}\,\dd s\nonumber\\*
    &\quad+C_7\int_0^t(t-s)^{-\frac{7}{8}}\|(u\cdot\nabla c)(\cdot,s)\|_{L^{\frac{8}{5}}(\RR)}\,\dd s\nonumber\\*
    &\le\|\nabla c_0\|_{L^4(\RR)}+2C_7C_5T_{\max}^{\frac{1}{2}}
    +8C_7C_6\sqrt{C_1}T_{\max}^{\frac{1}{8}}=:C_8. \label{eq:global-signal}
\end{align}

\emph{Step 3. The density bound and continuation.} Combining \eqref{eq:global-density}, \eqref{eq:global-velocity} and \eqref{eq:global-signal} we first have
\begin{align*}
    \|n(\nabla c+u)\|_{L^{\frac{8}{3}}(\RR)}
    &\le\|n\|_{L^8(\RR)}\big(\|\nabla c\|_{L^4(\RR)}+\|u\|_{L^4(\RR)}\big)
    \le C_5(C_8+C_6).
\end{align*}
Using the Duhamel representation, and applying the smoothing estimate of Neumann heat semigroup, one can find $C_9>0$ such that
\begin{align*}
    \|n(\cdot,t)\|_{L^\infty(\RR)}
    &\le\|n_0\|_{L^\infty(\RR)}
    +C_9\int_0^t(t-s)^{-\frac{7}{8}}\|[n(\nabla c+u)](\cdot,s)\|_{L^{\frac{8}{3}}(\RR)}\,\dd s\\
    &\le\|n_0\|_{L^\infty(\RR)}+8C_9C_5(C_8+C_6)T_{\max}^{\frac{1}{8}}
    \quad\text{for all }t\in(0,T_{\max}),
\end{align*}
which contradicts \eqref{eqn-extensibility}. Hence $T_{\max}=\infty$, and we conclude Theorem \ref{th-1} by Proposition \ref{prop-local existence}.
\end{proof}

\medskip
\noindent
\textbf{Conflict of interest.} The authors declare that they have no competing interests.

\medskip
\noindent
\textbf{Data availability.} No data were generated or analyzed in this study.

\medskip
\noindent
\textbf{Statements of AI assistance.} During this research, the author used an AI tool to explore possible proof strategies, including carrying out Step 2 in Section 2.6 through vorticity calculations. The tool also assisted the author in polishing the English writing throughout the manuscript and in checking intermediate computations. The author critically examined all suggestions, independently verified the final mathematical arguments, and takes full responsibility for the results and the content of this manuscript.

\appendix
\section{Local existence, uniqueness and extensibility}\label{app-local existence}

\subsection{Local existence and regularity of mild solutions}

Before going into details, we first recall some useful tools. For the next lemma we refer to Winkler \cite[Lemma~2.1]{Wink20}, Giga, Giga, and Saal \cite[Sections~4.1.2 and 4.1.4]{GGS10}, and Kusaba and Ozawa \cite[Lemma~2.1]{KO23}.
\begin{lemma}\label{lem:heat-semigroup}
	Let $(e^{t\Delta})_{t\geq0}$ be the heat semigroup on $\RR$. Then the following assertions hold.
	\begin{itemize}
		\item[(i)] Let $1\leq p<\infty$ and $\varphi\in W^{1,p}(\RR)$. Then for each $i\in\{1,2\}$,
		\[
		\partial_{x_i}e^{t\Delta}\varphi=e^{t\Delta}\partial_{x_i}\varphi
		\quad\text{in }\RR\quad\text{for all }t>0.
		\]
		
		\item[(ii)] Let $1\leq p\leq q\leq\infty$ and $k\in\mathbb N_0$. Then there exists $C_1=C_1(p,q,k)>0$ such that for every $\alpha\in\mathbb N_0^2$ with $|\alpha|=k$ and every $\varphi\in L^p(\RR)$,
		\[
		\|D_x^\alpha e^{t\Delta}\varphi\|_{L^q(\RR)}
		\leq C_1 t^{-\frac{k}{2}-\left(\frac{1}{p}-\frac{1}{q}\right)}\|\varphi\|_{L^p(\RR)}
		\quad\text{for all }t>0.
		\]
		
		\item[(iii)] Let $T>0$, $\lambda\in\{0,1\}$, $1\leq p\leq q\leq\infty$, and $\alpha\in\mathbb N_0^2$ with $|\alpha|=k$. Assume that
		\[
		\frac{k}{2}+\frac{1}{p}-\frac{1}{q}<1.
		\]
		Then for every $F\in C([0,T];L^p(\RR))$, the function
		\[
		v(t)=\int_0^t e^{-\lambda(t-s)}D_x^\alpha e^{(t-s)\Delta}F(s)\,\mathrm{d}s
		\quad\text{for }0<t\leq T
		\]
		lies in $C([0,T];L^q(\RR))$ and has the property that $v(0)=0$.
	\end{itemize}
\end{lemma}

On the whole plane we obtain the corresponding estimates for the Stokes semigroup by combining the Helmholtz decomposition \cite[Chapter~III]{Galdi11} with the preceding lemma.
\begin{lemma}\label{lem:stokes-semigroup}
	Let $1<p<\infty$, let $\mathcal{P}$ be the Helmholtz projection from $L^p(\RR;\mathbb R^2)$ onto $L^p_\sigma(\RR)$, and let $A=-\mathcal{P}\Delta$ be the Stokes operator on $L^p_\sigma(\RR)$ with domain $D(A)=W^{2,p}(\RR;\mathbb R^2)\cap L^p_\sigma(\RR)$. Then the following assertions hold.
	\begin{itemize}
		\item[(i)] If $\varphi\in W^{1,p}(\RR;\mathbb R^2)$, then for each $i\in\{1,2\}$,
		\[
		\partial_{x_i}e^{-tA}\mathcal{P}\varphi=e^{-tA}\mathcal{P}\partial_{x_i}\varphi
		\quad\text{in }\RR\quad\text{for all }t>0.
		\]
		In particular, if $\varphi\in W^{1,p}(\RR;\mathbb R^2)\cap L^p_\sigma(\RR)$, then $\partial_{x_i}e^{-tA}\varphi=e^{-tA}\partial_{x_i}\varphi$ for all $t>0$.
		
		\item[(ii)] Let $p\leq q\leq\infty$ and $k\in\mathbb N_0$. Then there exists $C(p,q,k)>0$ such that for every $\alpha\in\mathbb N_0^2$ with $|\alpha|=k$ and every $\varphi\in L^p(\RR;\mathbb R^2)$,
		\[
		\|D_x^\alpha e^{-tA}\mathcal{P}\varphi\|_{L^q(\RR;\mathbb R^2)}
		\leq C(p,q,k)t^{-\frac{k}{2}-\left(\frac{1}{p}-\frac{1}{q}\right)}
		\|\varphi\|_{L^p(\RR;\mathbb R^2)}
		\quad\text{for all }t>0.
		\]
		
		\item[(iii)] Let $T>0$, $\lambda\in\{0,1\}$, $p\leq q\leq\infty$, and $\alpha\in\mathbb N_0^2$ with $|\alpha|=k$. Assume that
		\[
		\frac{k}{2}+\frac{1}{p}-\frac{1}{q}<1.
		\]
		Then for every $F\in C([0,T];L^p(\RR;\mathbb R^2))$, the map
		\[
		t\longmapsto\int_0^t e^{-\lambda(t-s)}D_x^\alpha e^{-(t-s)A}\mathcal{P} F(s)\,\mathrm{d}s
		\]
		belongs to $C([0,T];L^q(\RR;\mathbb R^2))$ and vanishes at $t=0$.
	\end{itemize}
\end{lemma}

With these preparations, the following statement on the local existence of smooth solutions can be established by applying the contraction mapping theorem.
\begin{lemma}\label{lem-local existence and regularity of mild solutions}
	Assume \eqref{eqn-phi condition} and \eqref{eqn-initial condition}. There exist $T_{\max}\in(0,\infty]$ and a classical solution of \eqref{problem} satisfying \eqref{eqn-regularity of local classical solutions}. For $0<t<T_{\max}$ we have
	\begin{align}\label{eqn-n mild represetation}
		n(t)=e^{t\Delta}n_0-\int_0^t\nabla\cdot e^{(t-s)\Delta}\big[n(s)(\nabla c(s)+u(s))\big]\,\dd s,
	\end{align}
	and
	\begin{align}\label{eqn-c mild represetation}
		c(t)=e^{t(\Delta-1)}c_0+\int_0^t e^{(t-s)(\Delta-1)}\big[n(s)-u(s)\cdot\nabla c(s)\big]\,\dd s,
	\end{align}
	as well as
	\begin{align}\label{eqn-u mild represetation}
		u(t)=e^{-tA}u_0+\int_0^t e^{-(t-s)A}\mathcal{P}\big[n(s)\nabla\phi-(u(s)\cdot\nabla)u(s)\big]\,\dd s.
	\end{align}
	Moreover, we have
	\begin{align}\label{eqn-extensibility-begin}
		&\text{if }T_{\max}<\infty,\text{ then }\\
		&\quad\limsup_{t\nearrow T_{\max}}\left\{\|n(\cdot,t)\|_{L^\infty(\RR)}+\|n(\cdot,t)\|_{L^1(\RR)}\right.\nonumber\\
		&\qquad\qquad\quad\left.+\|c(\cdot,t)\|_{L^1(\RR)}+\|\nabla c(\cdot,t)\|_{L^4(\RR)\cap L^1(\RR)}+\|u(\cdot,t)\|_{W^{1,2}(\RR)}\right\}=\infty.\nonumber
	\end{align}
\end{lemma}

\begin{proof}
	By Lemmas~\ref{lem:heat-semigroup} and \ref{lem:stokes-semigroup} we can fix a common constant $C_1\ge1$ such that
	\begin{align}
		&\|\nabla\cdot e^{t\Delta}\varphi\|_{L^\infty(\RR)}\le C_1t^{-\frac{3}{4}}\|\varphi\|_{L^4(\RR)} &&\text{for all }t>0\quad\text{and}\quad\varphi\in L^4(\RR;\RR),\label{eqn-semigroup-div infty-4}\\
		&\|\nabla\cdot e^{t\Delta}\varphi\|_{L^1(\RR)}\le C_1t^{-\frac{1}{2}}\|\varphi\|_{L^1(\RR)} &&\text{for all }t>0\quad\text{and}\quad\varphi\in L^1(\RR;\RR),\label{eqn-semigroup-div 1-1}\\
		&\|\nabla e^{t\Delta}\varphi\|_{L^4(\RR)}\le C_1t^{-\frac{3}{4}}\|\varphi\|_{L^2(\RR)} &&\text{for all }t>0\quad\text{and}\quad\varphi\in L^2(\RR),\label{eqn-semigroup-grad 4-2}\\
		&\|\nabla e^{t\Delta}\varphi\|_{L^1(\RR)}\le C_1t^{-\frac{1}{2}}\|\varphi\|_{L^1(\RR)} &&\text{for all }t>0\quad\text{and}\quad\varphi\in L^1(\RR),\label{eqn-semigroup-grad 1-1}\\
		&\|e^{-tA}\mathcal{P}\varphi\|_{W^{1,2}(\RR)}\le C_1t^{-\frac{3}{4}}\|\varphi\|_{L^{\frac{4}{3}}(\RR)} &&\text{for all }0<t\le1\quad\text{and}\quad\varphi\in L^{\frac{4}{3}}(\RR;\RR)\label{eqn-semigroup-stokes 1,2-4/3}.
	\end{align}
	By the Gagliardo-Nirenberg inequality we can choose $C_2>1$ such that
	\begin{align}\label{eqn-gn 4-4-2}
		\|\varphi\|_{L^4(\RR)}\le C_2\|\nabla\varphi\|_{L^2(\RR)}^{\frac{1}{2}}\|\varphi\|_{L^2(\RR)}^{\frac{1}{2}}\quad\text{for all }\varphi\in W^{1,2}(\RR;\RR).
	\end{align}
	We choose $T\in(0,1)$ so small that
	\begin{align}\label{eqn-T1}
		&\max\left\{8C_1C_2R^2T^{\frac{1}{4}},4C_1C_2R^2T^{\frac{1}{2}},(R+R^2)T,4C_1C_2(R+R^2)T^{\frac{1}{4}},\right.\nonumber\\
		&\qquad\qquad\quad\left.2C_1(R+R^2)T^{\frac{1}{2}},\left(4C_1\|\nabla\phi\|_{L^\infty(\RR)}R+4C_1C_2R^2\right)T^{\frac{1}{4}}\right\}\le\frac{1}{6},
	\end{align}
	and
	\begin{align}\label{eqn-T2}
		&\max\left\{8C_1C_2RT^{\frac{1}{4}},4C_1C_2RT^{\frac{1}{2}},(1+2R)T,4C_1C_2(1+2R)T^{\frac{1}{4}},\right.\nonumber\\
		&\qquad\qquad\quad\left.2C_1C_2(1+2R)T^{\frac{1}{2}},4T^{\frac{1}{4}} C_1C_2(\|\nabla\phi\|_{L^\infty(\RR)}+2R)\right\}\le\frac{1}{12},
	\end{align}
	where
	\begin{align}\label{eqn-R}
		R:=\|n_0\|_{L^1(\RR)\cap L^\infty(\RR)}+\|c_0\|_{L^1(\RR)}+\|\nabla c_0\|_{L^1(\RR)\cap L^4(\RR)}+\|u_0\|_{W^{1,2}(\RR)}+1.
	\end{align}
	We seek a fixed point in
	\begin{align*}
		X:=C^0\left([0,T];(BUC(\RR)\cap L^1(\RR))\times(W^{1,1}(\RR)\cap W^{1,4}(\RR))\times W^{1,2}_\sigma(\RR)\right),
	\end{align*}
	equipped with the norm
	\begin{align*}
		&\|(n,c,u)\|_{X}\nonumber\\
		&:=\max_{t\in[0,T]}\left\{\|n(\cdot,t)\|_{L^1(\RR)\cap L^\infty(\RR)}+\|c(\cdot,t)\|_{L^1(\RR)}+\|\nabla c(\cdot,t)\|_{L^1(\RR)\cap L^4(\RR)}+\|u(\cdot,t)\|_{W^{1,2}(\RR)}\right\}.
	\end{align*}
	On the closed set
	\begin{align*}
		S:=\left\{(n,c,u)\in X:(n,c,u)(\cdot,0)=(n_0,c_0,u_0)\quad\text{and}\quad\|(n,c,u)\|_{X}\le R\right\},
	\end{align*}
	we define the components of $\Phi=(\Phi_1,\Phi_2,\Phi_3)$ by the right-hand sides of \eqref{eqn-n mild represetation}, \eqref{eqn-c mild represetation}, and \eqref{eqn-u mild represetation}, respectively.
	
	We next show that $\Phi$ maps $S$ into itself. Using \eqref{eqn-semigroup-div infty-4}, \eqref{eqn-gn 4-4-2}, \eqref{eqn-T1} and H\"older's inequality, we have
	\begin{align}\label{eqn-1329-1}
		&\|\Phi_1(n,c,u)\|_{L^\infty(\RR)}\nonumber\\
		&\le\|n_0\|_{L^\infty(\RR)}+C_1\int_0^t (t-s)^{-\frac{3}{4}}\|n(\nabla c+u)\|_{L^4(\RR)}\mathrm{d}s\nonumber\\
		&\le\|n_0\|_{L^\infty(\RR)}+C_1\int_0^t(t-s)^{-\frac{3}{4}}\left[\|n\|_{L^\infty(\RR)}\|\nabla c\|_{L^4(\RR)}+\|n\|_{L^\infty(\RR)}\|u\|_{L^4(\RR)}\right]\mathrm{d}s\nonumber\\
		&\le\|n_0\|_{L^\infty(\RR)}+C_1C_2\int_0^t(t-s)^{-\frac{3}{4}}\left[\|n\|_{L^\infty(\RR)}\|\nabla c\|_{L^4(\RR)}+\|n\|_{L^\infty(\RR)}\|\nabla u\|_{L^2(\RR)}^{\frac{1}{2}}\|u\|_{L^2(\RR)}^{\frac{1}{2}}\right]\mathrm{d}s\nonumber\\
		&\le\|n_0\|_{L^\infty(\RR)}+8C_1C_2T^{\frac{1}{4}}R^2\nonumber\\
		&\le\|n_0\|_{L^\infty(\RR)}+\frac{1}{6}\quad\text{for all }t\in[0,T].
	\end{align}
	Moreover, utilizing \eqref{eqn-semigroup-div 1-1}, \eqref{eqn-gn 4-4-2} and \eqref{eqn-T1}, we obtain
	\begin{align}\label{eqn-1329-2}
		&\|\Phi_1(n,c,u)\|_{L^1(\RR)}\nonumber\\
		&\le\|n_0\|_{L^1(\RR)}+C_1\int_0^t(t-s)^{-\frac{1}{2}}\|n(\nabla c+u)\|_{L^1(\RR)}\mathrm{d}s\nonumber\\
		&\le\|n_0\|_{L^1(\RR)}+C_1\int_0^t(t-s)^{-\frac{1}{2}}\left[\|n\|_{L^\infty(\RR)}\|\nabla c\|_{L^1(\RR)}+\|n\|_{L^{\frac{4}{3}}(\RR)}\|u\|_{L^4(\RR)}\right]\mathrm{d}s\nonumber\\
		&\le\|n_0\|_{L^1(\RR)}+C_1C_2\int_0^t(t-s)^{-\frac{1}{2}}\|n\|_{L^\infty(\RR)}\|\nabla c\|_{L^1(\RR)}\mathrm{d}s\nonumber\\
		&\quad+C_1C_2\int_0^t(t-s)^{-\frac{1}{2}}\|n\|_{L^{1}(\RR)}^{\frac{3}{4}}\|n\|_{L^\infty(\RR)}^{\frac{1}{4}}\|\nabla u\|_{L^2(\RR)}^{\frac{1}{2}}\|u\|_{L^2(\RR)}^{\frac{1}{2}}\mathrm{d}s\nonumber\\
		&\le\|n_0\|_{L^1(\RR)}+4C_1C_2T^{\frac{1}{2}}R^2\nonumber\\
		&\le\|n_0\|_{L^1(\RR)}+\frac{1}{6}\quad\text{for all }t\in[0,T].
	\end{align}
	In view of \eqref{eqn-T1}, we then have
	\begin{align}\label{eqn-1329-3}
		&\|\Phi_2(n,c,u)\|_{L^1(\RR)}\nonumber\\
		&\le\|c_0\|_{L^1(\RR)}+\int_0^t\|n-u\cdot\nabla c\|_{L^1(\RR)}\mathrm{d}s\nonumber\\
		&\le\|c_0\|_{L^1(\RR)}+\int_0^t\left[\|n\|_{L^1(\RR)}+\|u\|_{L^2(\RR)}\|\nabla c\|_{L^2(\RR)}\right]\mathrm{d}s\nonumber\\
		&\le\|c_0\|_{L^1(\RR)}+\int_0^t\left[\|n\|_{L^1(\RR)}+\|u\|_{L^2(\RR)}\|\nabla c\|_{L^1(\RR)}^{\frac{1}{3}}\|\nabla c\|_{L^4(\RR)}^{\frac{2}{3}}\right]\mathrm{d}s\nonumber\\
		&\le\|c_0\|_{L^1(\RR)}+T(R+R^2)\nonumber\\
		&\le\|c_0\|_{L^1(\RR)}+\frac{1}{6}\quad\text{for all }t\in[0,T].
	\end{align}
	Applying \eqref{eqn-semigroup-grad 4-2} and \eqref{eqn-T1}, we arrive at
	\begin{align}\label{eqn-1329-4}
		&\|\nabla\Phi_2(n,c,u)\|_{L^4(\RR)}\nonumber\\
		&\le\|\nabla c_0\|_{L^4(\RR)}+C_1\int_0^t(t-s)^{-\frac{3}{4}}\left[\|n\|_{L^2(\RR)}+\|u\|_{L^4(\RR)}\|\nabla c\|_{L^4(\RR)}\right]\mathrm{d}s\nonumber\\
		&\le\|\nabla c_0\|_{L^4(\RR)}+C_1C_2\int_0^t(t-s)^{-\frac{3}{4}}\left[\|n\|_{L^1(\RR)}^{\frac{1}{2}}\|n\|_{L^\infty(\RR)}^{\frac{1}{2}}+\|\nabla u\|_{L^2(\RR)}^{\frac{1}{2}}\|u\|_{L^2(\RR)}^{\frac{1}{2}}\|\nabla c\|_{L^4(\RR)}\right]\mathrm{d}s\nonumber\\
		&\le\|\nabla c_0\|_{L^4(\RR)}+4C_1C_2T^{\frac{1}{4}}(R+R^2)\nonumber\\
		&\le\|\nabla c_0\|_{L^4(\RR)}+\frac{1}{6}\quad\text{for all }t\in[0,T].
	\end{align}
	Using \eqref{eqn-semigroup-grad 1-1} and \eqref{eqn-T1}, we have
	\begin{align}\label{eqn-1329-5}
		&\|\nabla\Phi_2(n,c,u)\|_{L^1(\RR)}\nonumber\\
		&\le\|\nabla c_0\|_{L^1(\RR)}+C_1\int_0^t(t-s)^{-\frac{1}{2}}\|n-u\cdot\nabla c\|_{L^1(\RR)}\mathrm{d}s\nonumber\\
		&\le\|\nabla c_0\|_{L^1(\RR)}+C_1\int_0^t(t-s)^{-\frac{1}{2}}\left[\|n\|_{L^1(\RR)}+\|u\|_{L^2(\RR)}\|\nabla c\|_{L^2(\RR)}\right]\mathrm{d}s\nonumber\\
		&\le\|\nabla c_0\|_{L^1(\RR)}+2C_1T^{\frac{1}{2}}(R+R^2)\nonumber\\
		&\le\|\nabla c_0\|_{L^1(\RR)}+\frac{1}{6}\quad\text{for all }t\in[0,T].
	\end{align}
	For the velocity, using \eqref{eqn-semigroup-stokes 1,2-4/3}, \eqref{eqn-gn 4-4-2}, and \eqref{eqn-T1}, we have
	\begin{align}\label{eqn-1329-6}
		&\|\Phi_3(n,c,u)\|_{W^{1,2}(\RR)}\nonumber\\
		&\le\|u_0\|_{W^{1,2}(\RR)}+C_1\int_0^t(t-s)^{-\frac{3}{4}}\|n\nabla\phi-(u\cdot\nabla)u\|_{L^{\frac{4}{3}}(\RR)}\mathrm{d}s\nonumber\\
		&\le\|u_0\|_{W^{1,2}(\RR)}+C_1\int_0^t(t-s)^{-\frac{3}{4}}\|n\|_{L^1(\RR)}^{\frac{3}{4}}\|n\|_{L^\infty(\RR)}^{\frac{1}{4}}\|\nabla\phi\|_{L^\infty(\RR)}\mathrm{d}s\nonumber\\
		&\quad+C_1C_2\int_0^t(t-s)^{-\frac{3}{4}}\|\nabla u\|_{L^2(\RR)}^{\frac{1}{2}}\|u\|_{L^2(\RR)}^{\frac{1}{2}}\|\nabla u\|_{L^2(\RR)}\mathrm{d}s\nonumber\\
		&\le\|u_0\|_{W^{1,2}(\RR)}+4C_1\|\nabla\phi\|_{L^\infty(\RR)}T^{\frac{1}{4}}R+4C_1C_2R^2T^{\frac{1}{4}}\nonumber\\
		&\le\|u_0\|_{W^{1,2}(\RR)}+\frac{1}{6}\quad\text{for all }t\in[0,T].
	\end{align}
	Adding \eqref{eqn-1329-1}-\eqref{eqn-1329-6} and recalling the choice of radius in \eqref{eqn-R}, we obtain
	\begin{align}\label{2.10}
		\|\Phi(n,c,u)\|_{X}\le R\quad\text{for all }(n,c,u)\in S.
	\end{align}
	
	To prove the contraction estimate, fix $(n,c,u),(\widetilde n,\widetilde c,\widetilde u)\in S$. For the density we use \eqref{eqn-semigroup-div infty-4}, \eqref{eqn-gn 4-4-2}, and \eqref{eqn-T2} to obtain
	\begin{align*}
		&\|(\Phi_1(n,c,u))-(\Phi_1(\widetilde n,\widetilde c,\widetilde u))\|_{L^\infty(\RR)}\\
		&\quad=\biggl\|\int_0^t \nabla\cdot e^{(t-s)\Delta}\bigl[(n-\widetilde n)(u+\nabla c)+\widetilde n((u-\widetilde u)+\nabla(c-\widetilde c))\bigr]\,\mathrm{d}s\biggr\|_{L^\infty(\RR)}\\
		&\quad\leq C_1\int_0^t(t-s)^{-\frac{3}{4}}\Bigl[\|n-\widetilde n\|_{L^{\infty}(\RR)}(\|u\|_{L^4(\RR)}+\|\nabla c\|_{L^4(\RR)})\\
		&\qquad\qquad+\|\widetilde n\|_{L^{\infty}(\RR)}(\|u-\widetilde u\|_{L^4(\RR)}+\|\nabla(c-\widetilde c)\|_{L^4(\RR)})\Bigr]\,\mathrm{d}s\\
		&\quad\leq C_1C_2\cdot 2R \|(n,c,u)-(\widetilde n,\widetilde c,\widetilde u)\|_{X}\int_0^t(t-s)^{-\frac{3}{4}}\,\mathrm{d}s\\
		&\quad\le8T^{\frac{1}{4}} C_1C_2R \|(n,c,u)-(\widetilde n,\widetilde c,\widetilde u)\|_{X}\nonumber\\
		&\quad\le\frac{1}{12}\|(n,c,u)-(\widetilde n,\widetilde c,\widetilde u)\|_{X}\quad\text{for all }t\in[0,T].
	\end{align*}
	Meanwhile, we infer from \eqref{eqn-semigroup-div 1-1}, \eqref{eqn-gn 4-4-2} and \eqref{eqn-T2} that
	\begin{align*}
		&\|(\Phi_1(n,c,u))(t)-(\Phi_1(\widetilde n,\widetilde c,\widetilde u))(t)\|_{L^1(\RR)}\\
		&\quad=\biggl\|\int_0^t \nabla\cdot e^{(t-s)\Delta}\bigl[(n-\widetilde n)(u+\nabla c)+\widetilde n((u-\widetilde u)+\nabla(c-\widetilde c))\bigr]\,\mathrm{d}s\biggr\|_{L^1(\RR)}\\
		&\quad\leq C_1\int_0^t(t-s)^{-\frac{1}{2}}\Bigl[\|n-\widetilde n\|_{L^{\frac{4}{3}}(\RR)}(\|u\|_{L^4(\RR)}+\|\nabla c\|_{L^4(\RR)})\\
		&\qquad\qquad+\|\widetilde n\|_{L^{\frac{4}{3}}(\RR)}(\|u-\widetilde u\|_{L^4(\RR)}+\|\nabla(c-\widetilde c)\|_{L^4(\RR)})\Bigr]\,\mathrm{d}s\\
		&\quad\leq C_1\int_0^t(t-s)^{-\frac{1}{2}}\Bigl[
		\|n-\widetilde n\|_{L^1(\RR)}^{\frac{3}{4}}\|n-\widetilde n\|_{L^\infty(\RR)}^{\frac{1}{4}}
		(\|u\|_{L^4(\RR)}+\|\nabla c\|_{L^4(\RR)})\\
		&\qquad\qquad+\|\widetilde n\|_{L^1(\RR)}^{\frac{3}{4}}\|\widetilde n\|_{L^\infty(\RR)}^{\frac{1}{4}}(\|u-\widetilde u\|_{L^4(\RR)}+\|\nabla(c-\widetilde c)\|_{L^4(\RR)})\Bigr]\,\mathrm{d}s\\
		&\quad\leq C_1C_2\cdot 2R \|(n,c,u)-(\widetilde n,\widetilde c,\widetilde u)\|_{X}\int_0^t(t-s)^{-\frac{1}{2}}\,\mathrm{d}s\\
		&\quad\le4T^{\frac{1}{2}}C_1C_2R \|(n,c,u)-(\widetilde n,\widetilde c,\widetilde u)\|_{X}\\
		&\quad\leq\frac{1}{12}\|(n,c,u)-(\widetilde n,\widetilde c,\widetilde u)\|_{X}\quad\text{for all }t\in[0,T].
	\end{align*}
	As for the signal, thanks to H\"older's inequality and \eqref{eqn-T2}, we see that
	\begin{align*}
		&\|(\Phi_2(n,c,u))(t)-(\Phi_2(\widetilde n,\widetilde c,\widetilde u))(t)\|_{L^1(\RR)}\\
		&\quad=\biggl\|\int_0^t e^{(t-s)(\Delta-1)}\bigl[(n-\widetilde n)-(u-\widetilde u)\cdot\nabla c-\widetilde u\cdot\nabla(c-\widetilde c)\bigr]\,\mathrm{d}s\biggr\|_{L^1(\RR)}\\
		&\quad\leq \int_0^t\Bigl[\|n-\widetilde n\|_{L^1(\RR)}+\|u-\widetilde u\|_{L^2(\RR)}\|\nabla c\|_{L^2(\RR)}+\|\widetilde u\|_{L^2(\RR)}\|\nabla(c-\widetilde c)\|_{L^2(\RR)}\Bigr]\,\mathrm{d}s\\
		&\quad\leq T(1+2R)\|(n,c,u)-(\widetilde n,\widetilde c,\widetilde u)\|_{X}\\
		&\quad\leq\frac{1}{12}\|(n,c,u)-(\widetilde n,\widetilde c,\widetilde u)\|_{X}\quad\text{for all }t\in[0,T].
	\end{align*}
	Moreover, due to \eqref{eqn-semigroup-grad 4-2}, \eqref{eqn-gn 4-4-2} and \eqref{eqn-T2}, we have
	\begin{align*}
		&\|\nabla (\Phi_2(n,c,u))(t)-\nabla (\Phi_2(\widetilde n,\widetilde c,\widetilde u))(t)\|_{L^4(\RR)}\\
		&\quad=\biggl\|\int_0^t \nabla e^{(t-s)(\Delta-1)}\bigl[(n-\widetilde n)-(u-\widetilde u)\cdot\nabla c-\widetilde u\cdot\nabla(c-\widetilde c)\bigr]\,\mathrm{d}s\biggr\|_{L^4(\RR)}\\
		&\quad\leq C_1\int_0^t(t-s)^{-\frac{3}{4}}\Bigl[\|n-\widetilde n\|_{L^2(\RR)}+\|u-\widetilde u\|_{L^4(\RR)}\|\nabla c\|_{L^4(\RR)}+\|\widetilde u\|_{L^4(\RR)}\|\nabla(c-\widetilde c)\|_{L^4(\RR)}\Bigr]\,\mathrm{d}s\\
		&\quad\le 4T^{\frac{1}{4}} C_1C_2\,(1+2R)\|(n,c,u)-(\widetilde n,\widetilde c,\widetilde u)\|_{X}\\
		&\quad\leq\frac{1}{12}\|(n,c,u)-(\widetilde n,\widetilde c,\widetilde u)\|_{X}\quad\text{for all }t\in[0,T].
	\end{align*}
	Using \eqref{eqn-semigroup-grad 1-1}, \eqref{eqn-gn 4-4-2} and \eqref{eqn-T2} we obtain
	\begin{align*}
		&\|\nabla (\Phi_2(n,c,u))(t)-\nabla (\Phi_2(\widetilde n,\widetilde c,\widetilde u))(t)\|_{L^1(\RR)}\\
		&\quad=\biggl\|\int_0^t \nabla e^{(t-s)(\Delta-1)}\bigl[(n-\widetilde n)-(u-\widetilde u)\cdot\nabla c-\widetilde u\cdot\nabla(c-\widetilde c)\bigr]\,\mathrm{d}s\biggr\|_{L^1(\RR)}\\
		&\quad\leq C_1\int_0^t(t-s)^{-\frac{1}{2}}\Bigl[\|n-\widetilde n\|_{L^1(\RR)}+\|u-\widetilde u\|_{L^2(\RR)}\|\nabla c\|_{L^2(\RR)}+\|\widetilde u\|_{L^2(\RR)}\|\nabla(c-\widetilde c)\|_{L^2(\RR)}\Bigr]\,\mathrm{d}s\\
		&\quad\le 2T^{\frac{1}{2}} C_1C_2(1+2R)\|(n,c,u)-(\widetilde n,\widetilde c,\widetilde u)\|_{X}\\
		&\quad\leq\frac{1}{12}\|(n,c,u)-(\widetilde n,\widetilde c,\widetilde u)\|_{X}\quad\text{for all }t\in[0,T].
	\end{align*}
	For the velocity, it follows from \eqref{eqn-semigroup-stokes 1,2-4/3}, \eqref{eqn-gn 4-4-2}, and \eqref{eqn-T2} that
	\begin{align*}
		&\|(\Phi_3(n,c,u))(t)-(\Phi_3(\widetilde n,\widetilde c,\widetilde u))(t)\|_{W^{1,2}(\RR)}\\
		&\quad=\biggl\|\int_0^t e^{-(t-s)A}\mathcal{P}\bigl[(n-\widetilde n)\nabla\phi-((u-\widetilde u)\cdot\nabla)u-(\widetilde u\cdot\nabla)(u-\widetilde u)\bigr]\,\mathrm{d}s\biggr\|_{W^{1,2}(\RR)}\\
		&\quad\leq C_1\int_0^t(t-s)^{-\frac{3}{4}}\Bigl[\|n-\widetilde n\|_{L^{\frac{4}{3}}(\RR)}\|\nabla\phi\|_{L^\infty(\RR)}+\|u-\widetilde u\|_{L^4(\RR)}\|\nabla u\|_{L^2(\RR)}\\
		&\qquad+\|\widetilde u\|_{L^4(\RR)}\|\nabla(u-\widetilde u)\|_{L^2(\RR)}\Bigr]\,\mathrm{d}s\\
		&\quad\leq 4T^{\frac{1}{4}} C_1C_2\,(\|\nabla\phi\|_{L^\infty(\RR)}+2R)\|(n,c,u)-(\widetilde n,\widetilde c,\widetilde u)\|_{X}\\
		&\quad\leq\frac{1}{12}\|(n,c,u)-(\widetilde n,\widetilde c,\widetilde u)\|_{X}\quad\text{for all }t\in[0,T].
	\end{align*}
	Adding these six estimates and taking the maximum in time, we obtain
	\begin{align*}
		\|\Phi(n,c,u)-\Phi(\widetilde n,\widetilde c,\widetilde u)\|_{X}&\leq 6\cdot\frac{1}{12}\|(n,c,u)-(\widetilde n,\widetilde c,\widetilde u)\|_{X}\\
		&=\frac{1}{2}\|(n,c,u)-(\widetilde n,\widetilde c,\widetilde u)\|_{X},
	\end{align*}
	which, together with \eqref{2.10}, shows that $\Phi(S)\subset S$. Since $S$ is complete, we obtain a unique fixed point $(n,c,u)\in S$ by the Banach fixed point theorem.
	
	In a manner similar to the bootstrap argument used in \cite[Lemma 3.3]{HPW18}, and combining this with the velocity estimates obtained from maximal regularity for the Stokes system \cite[Lemmas III.2.3.1 and III.2.3.2]{Soh01}, \cite[Theorem 1.10.6 and Corollary 1.10.7]{Hie20}, we obtain \(n,c\in C^{2,1}(\RR\times(0,T))\) and \(u\in C^{2,1}(\RR\times(0,T);\mathbb{R}^2)\). By the Helmholtz decomposition \cite[Lemma II.2.5.1]{Soh01}, \cite[Proposition 1.10.4(a)]{Hie20}, we recover a pressure $p\in C^{1,0}(\RR\times(0,T))$ satisfying $\nabla p=(I-\mathcal{P})\big[n\nabla\phi-(u\cdot\nabla)u\big]$. Thus $(n,c,u,p)$ solves \eqref{problem} classically in $\RR\times(0,T)$. Continuing the solution by the same construction and using the semigroup property, we obtain \eqref{eqn-n mild represetation}, \eqref{eqn-c mild represetation}, and \eqref{eqn-u mild represetation} throughout the maximal interval $(0,T_{\max})$.
	
	To prove \eqref{eqn-extensibility-begin}, we write
	\begin{align*}
		\|(n,c,u)\|_{Y}:=\|n(\cdot,t)\|_{L^1(\RR)\cap L^\infty(\RR)}+\|c(\cdot,t)\|_{L^1(\RR)}+\|\nabla c(\cdot,t)\|_{L^1(\RR)\cap L^4(\RR)}+\|u(\cdot,t)\|_{W^{1,2}(\RR)}.
	\end{align*}
	Suppose $T_{\max}<\infty$ and
	\begin{align*}
		\lim_{t\nearrow T_{\max}}\|(n,c,u)\|_{Y}<\infty.
	\end{align*}
	Thus we can find $0<a<T_{\max}$, $M<\infty$, and $t_0$ such that
	\[
	\sup_{a\leq t<T_{\max}}\|(n,c,u)\|_{Y}\leq M,\quad T_*=T(1+M)>0,\quad\max\{a,T_{\max}-T_*\}<t_0<T_{\max}.
	\]
	Since the data $(n,c,u)(t_0)$ satisfy $1+\|(n,c,u)(t_0)\|_Y\leq1+M$, we have $T(1+\|(n,c,u)(t_0)\|_Y)\geq T_*$. Restarting the fixed point construction at $t_0$, we obtain a solution $(\widetilde{n},\widetilde{c},\widetilde{u})\in C([t_0,t_0+T_*];Y)$ extending the original solution beyond its maximal time $T_{\max}$. This contradiction implies that \eqref{eqn-extensibility-begin} is valid.
\end{proof}

\subsection{Uniqueness of classical solutions}

\begin{lemma}\label{lem-uniqueness of classical solutions}
	Assume that \eqref{eqn-phi condition} and \eqref{eqn-initial condition} hold. Then for every $T>0$, problem \eqref{problem} admits at most one classical solution $(n,c,u,p)$ in $\RR\times(0,T)$ satisfying
	\begin{align}\label{eqn-regularity of solution assumpted}
		\begin{cases}
			n\in C([0,T];BUC(\RR)\cap L^1(\RR))\cap C^{2,1}(\RR\times(0,T)),\\
			c\in C([0,T];W^{1,1}(\RR)\cap W^{1,4}(\RR))\cap C^{2,1}(\RR\times(0,T)),\\
			u\in C([0,T];W^{1,2}_\sigma(\RR))\cap C^{2,1}(\RR\times(0,T);\RR),\\
			p\in C^{1,0}(\RR\times(0,T)),
		\end{cases}
	\end{align}
	where the pressure is unique up to the addition of a continuous function of time.
\end{lemma}

\begin{proof}
	Let $(n_i,c_i,u_i,p_i)$, $i=1,2$, be two classical solutions with common initial data of problem \eqref{problem} in $\RR\times(0,T)$. Following \cite[Lemma~2.4]{Wink20}, we write
	\[
	w=n_1-n_2,\quad h=c_1-c_2,\quad v=u_1-u_2.
	\]
	Then from \eqref{problem}, using $\nabla\cdot u_i=0$, we obtain
	\begin{align}\label{eqn-difference system}
		\begin{cases}
			w_t=\Delta w-\nabla\cdot\big[w(\nabla c_1+u_1)+n_2(\nabla h+v)\big], &\text{in }\RR\times(0,T),\\
			h_t=\Delta h-h+w-u_1\cdot\nabla h-v\cdot\nabla c_2, &\text{in }\RR\times(0,T),\\
			v_t=\Delta v-(u_1\cdot\nabla)v-(v\cdot\nabla)u_2-\nabla(p_1-p_2)+w\nabla\phi, &\text{in }\RR\times(0,T),\\
			\nabla\cdot v=0, &\text{in }\RR\times(0,T),\\
			(w,h,v)|_{t=0}=(0,0,0) &\text{in }\RR.
		\end{cases}
	\end{align}
	From \eqref{eqn-regularity of solution assumpted}, interpolation and the embedding $W^{1,2}(\RR)\hookrightarrow L^4(\RR)$, we obtain
	\[
	n_i,\ c_i,\ \nabla c_i,\ u_i\in C([0,T];L^2(\RR)\cap L^4(\RR)).
	\]
	For any $\varepsilon>0$ and $f\in W^{1,2}_{\rm loc}(\RR)\cap L^2(\RR)$, we deduce from \eqref{eqn-gn 4-4-2} and Young's inequality that there exists $C_1,C_2>0$ such that
	\begin{align}
		\|\zeta_R f\|_{L^4(\RR)}^2
		&\le C_1\|\zeta_R f\|_{L^2(\RR)}
		\big(\|\zeta_R\nabla f\|_{L^2(\RR)}+\|f\nabla\zeta_R\|_{L^2(\RR)}\big)\nonumber\\
		&\le\varepsilon\intr\zeta_R^2|\nabla f|^2\dx
		+C_2(\varepsilon)\intr\zeta_R^2|f|^2\dx
		+\intr|\nabla\zeta_R|^2|f|^2\dx. \label{eqn-localized interpolation}
	\end{align}
	
	Testing the first equation in \eqref{eqn-difference system} with $\zeta_R^2w$, using \eqref{eqn-regularity of solution assumpted}, we obtain $C_3>0$ such that
	\begin{align*}
		&\frac{1}{2}\frac{\mathrm d}{\mathrm dt}\intr\zeta_R^2w^2\dx+\intr\zeta_R^2|\nabla w|^2\dx\\
		&=-2\intr\zeta_R w\nabla\zeta_R\cdot\nabla w\dx\\
		&\quad+\intr(\zeta_R\nabla w+2w\nabla\zeta_R)\cdot
		\zeta_R\big[w(\nabla c_1+u_1)+n_2(\nabla h+v)\big]\dx\\
		&\le\frac{1}{4}\intr\zeta_R^2|\nabla w|^2\dx
		+C_3\intr|\nabla\zeta_R|^2w^2\dx+C_3\|\zeta_R w\|_{L^4(\RR)}^2
		+C_3\intr\zeta_R^2(|\nabla h|^2+|v|^2)\dx
	\end{align*}
	Since \eqref{eqn-uniform tails} guarantees that
	\[
	\intr|\nabla\zeta_R|^2w^2\dx\le\|\xi'\|_{L^\infty(\mathbb R)}^2\|w\|_{L^2(A_R)}^2\to 0\quad\text{as }R\to\infty,
	\]
	we employ \eqref{eqn-localized interpolation} with $f=w$ and choose $\varepsilon$ small enough to obtain
	\begin{align}\label{eqn-difference n}
		\frac{1}{2}\frac{\mathrm d}{\mathrm dt}\intr\zeta_R^2w^2\dx+\frac{1}{2}\intr\zeta_R^2|\nabla w|^2\dx\le C_4\intr\zeta_R^2(w^2+|\nabla h|^2+|v|^2)\dx+o_R(1)
	\end{align}
	as $R\to\infty$.
	
	Using the second equation in \eqref{eqn-difference system} and \eqref{eqn-regularity of solution assumpted}, one can find $C_5>0$ such that
	\begin{align*}
		&\frac{1}{2}\frac{\mathrm d}{\mathrm dt}\intr\zeta_R^2|\nabla h|^2\dx
		+\intr\zeta_R^2(|D^2h|^2+|\nabla h|^2)\dx\\
		&=-2\intr\zeta_R\nabla\zeta_R\cdot(D^2h\,\nabla h)\dx
		+\intr\zeta_R^2\nabla h\cdot\nabla w\dx\\
		&\quad+\intr(\zeta_R\Delta h+2\nabla\zeta_R\cdot\nabla h)
		\zeta_R(u_1\cdot\nabla h+v\cdot\nabla c_2)\dx\\
		&\le\frac{1}{4}\intr\zeta_R^2|D^2h|^2\dx
		+C_5\intr|\nabla\zeta_R|^2|\nabla h|^2\dx\\
		&\quad+\intr\zeta_R^2|\nabla h|^2\dx+\frac{1}{4}\intr\zeta_R^2|\nabla w|^2\dx+C_5\|\zeta_R\nabla h\|_{L^4(\RR)}^2+C_5\|\zeta_R v\|_{L^4(\RR)}^2,
	\end{align*}
	where we used $|\Delta h|^2\le2|D^2h|^2$. Using \eqref{eqn-localized interpolation} and \eqref{eqn-uniform tails}, and arguing as in the derivation of \eqref{eqn-difference n}, we conclude that there exists \(C_6>0\) such that, as $R\to\infty$,
	\begin{align}\label{eqn-difference c}
		&\frac{1}{2}\frac{\mathrm d}{\mathrm dt}\intr\zeta_R^2|\nabla h|^2\dx
		+\frac{1}{2}\intr\zeta_R^2|D^2h|^2\dx\nonumber\\
		&\quad\le\frac{1}{4}\intr\zeta_R^2(|\nabla w|^2+|\nabla v|^2)\dx
		+C_6\intr\zeta_R^2(|\nabla h|^2+|v|^2)\dx+o_R(1).
	\end{align}
	
	According to \eqref{eqn-regularity of solution assumpted} and H\"older's inequality, we first see that
	\begin{align*}
		\|n_i\nabla\phi-(u_i\cdot\nabla)u_i\|_{L^{\frac{4}{3}}(\RR)}
		&\le\|n_i\|_{L^{\frac{4}{3}}(\RR)}\|\nabla\phi\|_{L^\infty(\RR)}
		+\|u_i\|_{L^4(\RR)}\|\nabla u_i\|_{L^2(\RR)},
	\end{align*}
	which, combined with the fact that $\nabla p_i=(I-\mathcal{P})\big[n_i\nabla\phi-(u_i\cdot\nabla)u_i\big]$, implies that
	\begin{align*}
		\sup_{0<t<T}\|\nabla p_i(t)\|_{L^{\frac{4}{3}}(\RR)}<\infty.
	\end{align*}
	Hence, from \eqref{eqn-uniform tails} we see that
	\begin{align}\label{eqn-pressure tail}
		\left|\intr\zeta_R^2v\cdot\nabla(p_1-p_2)\dx\right|
		&=\left|\intr(\zeta_R^2-1)v\cdot\nabla(p_1-p_2)\dx\right|\nonumber\\
		&\le\|v\|_{L^4(\RR\setminus B_R)}
		\|\nabla(p_1-p_2)\|_{L^{\frac{4}{3}}(\RR)}\to 0\quad\text{as }R\to\infty.
	\end{align}
	We now test the third equation in \eqref{eqn-difference system} with $\zeta_R^2v$. Since $\nabla\cdot u_1=0$, we have from \eqref{eqn-difference system} and Young's inequality that there is $C_7>0$ such that 
	\begin{align*}
		&\frac{1}{2}\frac{\mathrm d}{\mathrm dt}\intr\zeta_R^2|v|^2\dx+\intr\zeta_R^2|\nabla v|^2\dx\\
		&=\frac{1}{2}\intr|v|^2\Delta(\zeta_R^2)\dx+\intr\zeta_R|v|^2u_1\cdot\nabla\zeta_R\dx\\
		&\quad-\intr\zeta_R^2(v\cdot\nabla)u_2\cdot v\dx+\intr\zeta_R^2 w\nabla\phi\cdot v\dx
		-\intr\zeta_R^2 v\cdot\nabla(p_1-p_2)\dx\\
		&\le C_7\|v\|_{L^2(A_R)}^2+C_7\|u_1\|_{L^2(\RR)}\|v\|_{L^4(A_R)}^2
		+\|\nabla u_2\|_{L^2(\RR)}\|\zeta_Rv\|_{L^4(\RR)}^2\\
		&\quad+\frac{1}{2}\|\nabla\phi\|_{L^\infty(\RR)}
		\intr\zeta_R^2(w^2+|v|^2)\dx+o_R(1)\quad\text{as }R\to\infty.
	\end{align*}
	Arguing as in the derivation of \eqref{eqn-difference n}, and using \eqref{eqn-uniform tails} and \eqref{eqn-localized interpolation}, we obtain $C_8>0$ such that
	\begin{align}\label{eqn-difference u}
		\frac{1}{2}\frac{\mathrm d}{\mathrm dt}\intr\zeta_R^2|v|^2\dx
		+\frac{1}{2}\intr\zeta_R^2|\nabla v|^2\dx
		\le C_8\intr\zeta_R^2(w^2+|v|^2)\dx+o_R(1)\quad\text{as }R\to\infty.
	\end{align}
	Set
	\[
	y_R(t):=\frac{1}{2}\intr\zeta_R^2(w^2+|\nabla h|^2+|v|^2)\dx.
	\]
	Adding \eqref{eqn-difference n}, \eqref{eqn-difference c} and \eqref{eqn-difference u}, one can find $C_9>0$ such that
	\begin{align*}
		y_R'(t)+\frac{1}{4}\intr\zeta_R^2(|\nabla w|^2+2|D^2h|^2+|\nabla v|^2)\dx
		\le C_9y_R(t)+o_R(1)\quad\text{as }R\to\infty.
	\end{align*}
	Recalling $y_R(0)=0$, we integrate over $(a,t)$ with an integrating factor and let $a\searrow0$ to obtain $0\le y_R(t)\to 0$ as $R\to\infty$. Hence $w=v=0$ and $\nabla h=0$. This shows the uniqueness.
\end{proof}

\subsection{Positivity, mass conservation and the refined blow-up criterion}

\begin{lemma}\label{lem-positivity}
	Suppose that \eqref{eqn-phi condition} and \eqref{eqn-initial condition} hold. Then the solution of \eqref{problem} constructed in Lemma~\ref{lem-local existence and regularity of mild solutions} satisfies $n>0$ and $c>0$ in $\RR\times(0,T_{\max})$.
\end{lemma}

\begin{proof}
	Fix $T\in(0,T_{\max})$ and write $s_-=\max\{-s,0\}$. As in \cite[Lemma~2.5]{Wink20}, we use the identities
	\[
	\frac{\mathrm d}{\mathrm ds}\frac{s_-^2}{2}=-s_-,
	\quad \nabla n_-=-\mathbf 1_{\{n<0\}}\nabla n
	\]
	to test the first equation in \eqref{problem} with $-\zeta_R^2 n_-$. We find
	\begin{align*}
		&\frac{1}{2}\frac{\mathrm d}{\mathrm dt}\intr\zeta_R^2n_-^2\dx+\intr\zeta_R^2|\nabla n_-|^2\dx\\
		&=-2\intr\zeta_R n_-\nabla\zeta_R\cdot\nabla n_-\dx
		+\intr\zeta_R^2 n_-(\nabla c+u)\cdot\nabla n_-\dx\\
		&\quad+2\intr\zeta_R n_-^2(\nabla c+u)\cdot\nabla\zeta_R\dx\\
		&\le\frac{1}{2}\intr\zeta_R^2|\nabla n_-|^2\dx
		+5\intr|\nabla\zeta_R|^2n_-^2\dx
		+2\|\nabla c+u\|_{L^4(\RR)}^2\|\zeta_R n_-\|_{L^4(\RR)}^2.
	\end{align*}
	Since $\sup_{0\le t\le T}\|\nabla c(t)+u(t)\|_{L^4(\RR)}<\infty$, we use \eqref{eqn-localized interpolation} to find $C_1,C_2>0$ independent of $R$ such that
	\begin{align*}
		\frac{\mathrm d}{\mathrm dt}\intr\zeta_R^2n_-^2\dx
		\le C_1\intr\zeta_R^2n_-^2\dx+C_2\|n\|_{L^2(A_R)}^2.
	\end{align*}
	Using $(n_0)_-=0$ and \eqref{eqn-uniform tails}, we obtain that
	\begin{align*}
		\intr\zeta_R^2 n_-^2(\cdot,t)\dx
		&\le C_2\int_0^t e^{C_1(t-s)}\|n(\cdot,s)\|_{L^2(A_R)}^2\,\mathrm ds
		\to0\quad\text{as }R\to\infty.
	\end{align*}
	Hence $n\ge0$. Testing the second equation in \eqref{problem} with $-\zeta_R^2c_-$,and using $\nabla\cdot u=0$, we see that there exists $C_3>0$ such that
	\begin{align*}
		&\frac{1}{2}\frac{\mathrm d}{\mathrm dt}\intr\zeta_R^2c_-^2\dx
		+\intr\zeta_R^2(|\nabla c_-|^2+c_-^2)\dx\\
		&=-2\intr\zeta_R c_-\nabla\zeta_R\cdot\nabla c_-\dx
		-\intr\zeta_R^2 nc_-\dx+\intr\zeta_R c_-^2 u\cdot\nabla\zeta_R\dx\\
		&\le\intr\zeta_R^2|\nabla c_-|^2\dx
		+C_3\|c\|_{L^2(A_R)}^2+C_3\|u\|_{L^2(\RR)}\|c\|_{L^4(A_R)}^2,
	\end{align*}
	which implies that
	\[
	\intr c_-^2(\cdot,t)\dx\le2C_3\lim_{R\to\infty}\int_0^t\big(\|c\|_{L^2(A_R)}^2+\|u\|_{L^2(\RR)}\|c\|_{L^4(A_R)}^2\big)\,\mathrm ds=0.
	\]
	
	To prove strict positivity, suppose that $n(x_0,t_0)=0$ for some $0<t_0<T$. Since $n_0\not\equiv0$ and $n(t)\to n_0$ in $BUC(\RR)$, there exist $x_1\in\RR$ and $s\in(0,t_0)$ such that $n(x_1,s)>0$. Fix $0<a<s<t_0<b<T$ and a ball $B$ containing $x_0,x_1$. Choosing $\lambda\ge\|\Delta c\|_{L^\infty(B\times(a,b))}$, we obtain
	\[
	\big[\partial_t-\Delta+(\nabla c+u)\cdot\nabla+\lambda+\Delta c\big]
	(e^{-\lambda t}n)=0,\quad \lambda+\Delta c\ge0
	\]
	in $B\times(a,b)$. By the strong maximum principle \cite[Section~7.1.4, Theorem~12(ii)]{Evans10}, we would have $n(x_1,s)=0$, contrary to our choice of the earlier point. Thus $n>0$. At an interior zero of $c\ge0$, the signal equation would imply
	\[
	c_t=0,\quad\nabla c=0,\quad\Delta c\ge0.
	\]
	Particularly, this yields that $0<n=c_t-\Delta c+c+u\cdot\nabla c\le0$. This contradiction proves $c>0$. Since $T<T_{\max}$ was arbitrary, we arrive at that $n>0$ and $c>0$ in $\RR\times(0,T_{\max})$.
\end{proof}

\begin{lemma}\label{lem-mass conservation}
	Suppose that \eqref{eqn-phi condition} and \eqref{eqn-initial condition} hold. Then the solution of \eqref{problem} constructed in Lemma~\ref{lem-local existence and regularity of mild solutions} satisfies \eqref{eqn-mass conservation} and
	\begin{align}\label{eqn-l1 estimate of c}
		\|c(\cdot,t)\|_{L^1(\RR)}\le\max\big\{\|c_0\|_{L^1(\RR)},\|n_0\|_{L^1(\RR)}\big\}
		\quad\text{for all }t\in(0,T_{\max}).
	\end{align}
\end{lemma}

\begin{proof}
	Fix $T\in(0,T_{\max})$. Testing the first equation in \eqref{problem} with $\zeta_R$ as in \cite[Lemma~2.6]{Wink20}, we obtain
	\begin{align*}
		\frac{\mathrm d}{\mathrm dt}\intr\zeta_R n\dx
		&=\intr n\Delta\zeta_R\dx+\intr n(\nabla c+u)\cdot\nabla\zeta_R\dx,
	\end{align*}
	which, together with \eqref{eqn-cutoff bounds} and \eqref{eqn-uniform tails}, implies that there exists $C_1>0$ such that
	\begin{align*}
		\left|\frac{\mathrm d}{\mathrm dt}\intr\zeta_R n\dx\right|
		&\le C_1\|n\|_{L^1(A_R)}
		+C_1\|n\|_{L^2(A_R)}\|\nabla c+u\|_{L^2(\RR)}\to 0\quad\text{as }R\to\infty.
	\end{align*}
	We integrate in time and let $R\to\infty$ to conclude that
	\[
	\intr n(x,t)\dx-\intr n_0(x)\dx
	=\lim_{R\to\infty}\intr\zeta_R(x)(n(x,t)-n_0(x))\dx=0.
	\]
	
	Furthermore, Using $\nabla\cdot u=0$ and the second equation in \eqref{problem}, we obtain
	\begin{align*}
		\frac{\mathrm d}{\mathrm dt}\left(e^t\intr\zeta_R c\dx\right)&=e^t\left(\intr c\Delta\zeta_R\dx+\intr cu\cdot\nabla\zeta_R\dx+\intr\zeta_R n\dx\right),
	\end{align*}
	which implies that there exists $C_2>0$ such that
	\begin{align*}
		&\left|\frac{\mathrm d}{\mathrm dt}\left(e^t\intr\zeta_R c\dx\right)-e^tm\right|\\
		&\le C_2 e^T\big(\|c\|_{L^1(A_R)}
		+\|c\|_{L^2(A_R)}\|u\|_{L^2(\RR)}+\|n\|_{L^1(\RR\setminus B_R)}\big)\to 0\quad\text{as }R\to\infty.
	\end{align*}
	In view of Lemma \ref{lem-positivity}, we integrate over $(0,t)$ and let $R\to\infty$ to see that
	\begin{align*}
		\|c(\cdot,t)\|_{L^1(\RR)}
		&=e^{-t}\|c_0\|_{L^1(\RR)}+e^{-t}m\int_0^t e^s\,\mathrm ds\\
		&=e^{-t}\|c_0\|_{L^1(\RR)}+(1-e^{-t})m
		\le\max\big\{\|c_0\|_{L^1(\RR)},m\big\},
	\end{align*}
	which proves \eqref{eqn-l1 estimate of c}.
\end{proof}

\begin{lemma}\label{lem-extensibility}
	Suppose that \eqref{eqn-phi condition} and \eqref{eqn-initial condition} hold. Then the solution of \eqref{problem} constructed in Lemma~\ref{lem-local existence and regularity of mild solutions} satisfies \eqref{eqn-extensibility}.
\end{lemma}

\begin{proof}
	Suppose for a contradiction that $T_{\max}<\infty$ and
	$\limsup_{t\nearrow T_{\max}}\|n(\cdot,t)\|_{L^\infty(\RR)}<\infty$.
	By continuity and Lemmas \ref{lem-positivity} and \ref{lem-mass conservation}, we fix $C_1:=\sup_{0\le t<T_{\max}}\|n(\cdot,t)\|_{L^\infty(\RR)}<\infty$ such that
	\begin{align}\label{eqn-continuation force}
		\|n(\cdot,t)\|_{L^2(\RR)}^2\le mC_1,\quad\text{and}\quad
		\|n(\cdot,t)\nabla\phi\|_{L^2(\RR)}^2\le mC_1\|\nabla\phi\|_{L^\infty(\RR)}^2=:C_2.
	\end{align}
	
	\emph{Step 1. Bounds for the velocity and its gradient.}
	Fix $0<a<t<T<T_{\max}$. Testing the fluid equation with $\zeta_R^2u$, we obtain
	\begin{align*}
		&\frac{1}{2}\frac{\mathrm d}{\mathrm dt}\intr\zeta_R^2|u|^2\dx+\intr\zeta_R^2|\nabla u|^2\dx\\
		&=\frac{1}{2}\intr|u|^2\Delta(\zeta_R^2)\dx+\intr\zeta_R|u|^2u\cdot\nabla\zeta_R\dx
		-\intr\zeta_R^2u\cdot\nabla p\dx+\intr\zeta_R^2 n\nabla\phi\cdot u\dx.
	\end{align*}
	Integrating this from $a$ to $t$, we let $R\to\infty$ and then $a\searrow0$ to obtain
	\begin{align}\label{eqn-continuation velocity}
		\|u(\cdot,t)\|_{L^2(\RR)}^2
		\le e^t\left(\|u_0\|_{L^2(\RR)}^2+C_2\int_0^t e^{-s}\,\mathrm ds\right).
	\end{align}
	Similar to \eqref{eqn-vorticity-global}, we have
	\begin{align*}
		\|\nabla u(t)\|_{L^2(\RR)}^2+\int_0^t\|\Delta u(s)\|_{L^2(\RR)}^2\,\dd s
		\le\|\nabla u_0\|_{L^2(\RR)}^2+2\int_0^t\|n(s)\nabla\phi\|_{L^2(\RR)}^2\,\dd s,
	\end{align*}
	which combined with \eqref{eqn-continuation velocity} shows that
	\begin{align}\label{eqn-continuation flow bound}
		C_3:=\sup_{0\le t<T_{\max}}
		\big(\|u(\cdot,t)\|_{W^{1,2}(\RR)}+\|u(\cdot,t)\|_{L^4(\RR)}\big)<\infty.
	\end{align}
	
	\emph{Step 2. Bounds for the signal gradient.}
	We adapt the argument in \cite[Lemmas~2.3 and 2.7]{Wink20} to include transport by the fluid. For $0<a<t<T_{\max}$ we have from \eqref{eqn-c mild represetation} that
	\begin{align*}
		\nabla c(t)&=e^{(t-a)(\Delta-1)}\nabla c(a)+\int_a^t\nabla e^{(t-s)(\Delta-1)}
		\big[n(s)-u(s)\cdot\nabla c(s)\big]\,\mathrm ds.
	\end{align*}
	Applying Lemma~\ref{lem:heat-semigroup} together with \eqref{eqn-continuation force} and \eqref{eqn-continuation flow bound}, we find $C_4>0$ such that
	\begin{align}\label{eqn-2002-1}
		\|\nabla c(t)\|_{L^4(\RR)}
		&\le\|\nabla c(a)\|_{L^4(\RR)}+C_4\int_a^t(t-s)^{-\frac{3}{4}}
		\|n(s)-u(s)\cdot\nabla c(s)\|_{L^2(\RR)}\,\mathrm ds\nonumber\\
		&\le\|\nabla c(a)\|_{L^4(\RR)}+C_4\int_a^t(t-s)^{-\frac{3}{4}}
		\big(\sqrt{mC_1}+C_3\|\nabla c(s)\|_{L^4(\RR)}\big)\,\mathrm ds
	\end{align}
	and
	\begin{align}\label{eqn-2002-2}
		\|\nabla c(t)\|_{L^1(\RR)}
		&\le\|\nabla c(a)\|_{L^1(\RR)}+C_4\int_a^t(t-s)^{-\frac{1}{2}}
		\|n(s)-u(s)\cdot\nabla c(s)\|_{L^1(\RR)}\,\mathrm ds\nonumber\\
		&\le\|\nabla c(a)\|_{L^1(\RR)}+C_4\int_a^t(t-s)^{-\frac{1}{2}}
		\big(m+C_3\|\nabla c(s)\|_{L^2(\RR)}\big)\,\mathrm ds.
	\end{align}
	We now choose $a\in(0,T_{\max})$ sufficiently close to $T_{\max}$ such that
	\[
	C_3C_4\big(4(T_{\max}-a)^{\frac{1}{4}}+2(T_{\max}-a)^{\frac{1}{2}}\big)\le\frac{1}{2}.
	\]
	For each $b\in(a,T_{\max})$, we set
	\[
	M_b:=\sup_{a\le t\le b}\big(\|\nabla c(t)\|_{L^1(\RR)}+\|\nabla c(t)\|_{L^4(\RR)}\big)<\infty.
	\]
	Using \eqref{eqn-2002-1} and \eqref{eqn-2002-2}, we deduce that
	\begin{align*}
		M_b\le\|\nabla c(a)\|_{L^1(\RR)}+\|\nabla c(a)\|_{L^4(\RR)}+4C_4\sqrt{mC_1}(T_{\max}-a)^{\frac{1}{4}}+2C_4m(T_{\max}-a)^{\frac{1}{2}}+\frac{1}{2}M_b,
	\end{align*}
	which implies $\sup_{a<b<T_{\max}}M_b<\infty$. In view of \eqref{eqn-l1 estimate of c}, we conclude that
	\[
	\sup_{0\le t<T_{\max}}\big(\|c(t)\|_{L^1(\RR)}+\|\nabla c(t)\|_{L^1(\RR)}+\|\nabla c(t)\|_{L^4(\RR)}\big)<\infty.
	\]
	Together with \eqref{eqn-continuation force} and \eqref{eqn-continuation flow bound}, this contradicts \eqref{eqn-extensibility-begin} and proves \eqref{eqn-extensibility}.
\end{proof}

\begin{proof}[Proof of Proposition \ref{prop-local existence}]
	We first use Lemmas \ref{lem-local existence and regularity of mild solutions} and \ref{lem-uniqueness of classical solutions}, to know that the solution exists and is unique in the class \eqref{eqn-regularity of local classical solutions}, with the pressure determined up to an additive continuous function of time. Furthermore, Lemma \ref{lem-positivity} guarantees that both the density and the signal are positive. From Lemmas \ref{lem-mass conservation} and \ref{lem-extensibility} we obtain \eqref{eqn-mass conservation} and \eqref{eqn-extensibility}, respectively.
\end{proof}

\end{document}